\documentclass[11pt,letterpaper,reqno]{amsart}
\usepackage[textwidth=6.05in,hcentering,vmargin=.96in,headheight=14pt,headsep=17pt]{geometry}
\usepackage[T1]{fontenc}
\usepackage{lmodern,amsmath,amssymb,amsthm,mathtools}
\usepackage{enumitem,needspace,etoolbox}
\usepackage[expansion=false]{microtype}
\usepackage{xcolor}
\usepackage[hidelinks,hypertexnames=false]{hyperref}
\hypersetup{pdftitle={Smooth Modules for Affine Lie Superalgebras II}}
\hypersetup{pdfauthor={Lingen Ding, Xiangqian Guo, Yan Wang, Jiaxuan Yao}}
\makeatletter
\renewcommand{\section}{\@startsection{section}{1}
 \z@{1.25\linespacing\@plus.4\linespacing}{.72\linespacing}
 {\normalfont\large\bfseries\centering}}
\renewcommand{\subsection}{\@startsection{subsection}{2}
 \z@{1.12\linespacing\@plus.3\linespacing}{.5\linespacing}
 {\normalfont\bfseries}}
\makeatother
\numberwithin{equation}{section}
\newtheoremstyle{mainresults}{10pt plus 2pt minus 1pt}{6pt plus 1pt}
  {\itshape}{}{\bfseries}{.}{.55em}{}
\newtheoremstyle{exposition}{10pt plus 2pt minus 1pt}{6pt plus 1pt}
  {\normalfont}{}{\bfseries}{.}{.55em}{}
\theoremstyle{mainresults}
\newtheorem{lemma}{Lemma}[section]
\newtheorem{theorem}[lemma]{Theorem}
\newtheorem{proposition}[lemma]{Proposition}
\newtheorem{corollary}[lemma]{Corollary}
\newtheorem{maintheorem}{Theorem}

\theoremstyle{exposition}
\newtheorem{definition}[lemma]{Definition}
\newtheorem{example}[lemma]{Example}
\newtheorem{remark}[lemma]{Remark}
\newcommand{\C}{\mathbb C}
\newcommand{\R}{\mathbb R}
\newcommand{\Z}{\mathbb Z}
\newcommand{\g}{\mathfrak g}
\newcommand{\h}{\mathfrak h}
\newcommand{\ghat}{\widehat{\mathfrak g}}
\newcommand{\gtilde}{\widetilde{\mathfrak g}}
\newcommand{\Mtilde}{\widetilde M}
\newcommand{\Mhat}{\widehat M}
\newcommand{\p}{\mathfrak p}
\newcommand{\q}{\mathfrak q}
\newcommand{\cC}{\mathfrak c}
\newcommand{\bB}{\mathfrak b}
\newcommand{\osp}{\mathfrak{osp}}
\newcommand{\psl}{\mathfrak{psl}}
\newcommand{\slie}{\mathfrak{sl}}
\newcommand{\Span}{\operatorname{span}}
\newcommand{\Ht}{\operatorname{Ht}}
\newcommand{\rk}{\operatorname{rank}}
\newcommand{\str}{\operatorname{str}}
\newcommand{\ad}{\operatorname{ad}}
\newcommand{\eps}{\varepsilon}
\newcommand{\normalorder}[1]{\mathopen{:}#1\mathclose{:}}
\newcommand{\proofcase}[1]{\par\addvspace{.55\baselineskip}\noindent
  \textbf{Case #1.}\enspace}
\BeforeBeginEnvironment{lemma}{\Needspace{8\baselineskip}}
\BeforeBeginEnvironment{theorem}{\Needspace{8\baselineskip}}
\BeforeBeginEnvironment{maintheorem}{\Needspace{7\baselineskip}}
\BeforeBeginEnvironment{corollary}{\Needspace{9\baselineskip}}
\BeforeBeginEnvironment{proposition}{\Needspace{8\baselineskip}}
\BeforeBeginEnvironment{example}{\Needspace{8\baselineskip}}
\BeforeBeginEnvironment{remark}{\Needspace{7\baselineskip}}
\AtBeginDocument{%
  \setlength{\abovedisplayskip}{8pt plus 2pt minus 2pt}%
  \setlength{\belowdisplayskip}{8pt plus 2pt minus 2pt}%
  \setlength{\abovedisplayshortskip}{4pt plus 2pt}%
  \setlength{\belowdisplayshortskip}{6pt plus 2pt minus 1pt}%
}
\title[Smooth modules for affine Lie superalgebras II]
 {Smooth Modules for Affine Lie Superalgebras~II}
\author{Lingen Ding}
\address{\normalfont School of Mathematics, Foshan University, Foshan 528000, P.R. China}
\email{lingending@fosu.edu.cn}
\author{Xiangqian Guo}
\address{\normalfont School of Mathematics and Information Science, Guangzhou University, Guangzhou, P.R. China}
\email{guoxq@gzhu.edu.cn}
\author{Yan Wang}
\address{\normalfont School of Mathematics, Tianjin University, Tianjin, P.R. China}
\email{wangyan09@tju.edu.cn}
\author{Jiaxuan Yao}
\address{\normalfont School of Mathematics and Information Science, Guangzhou University, Guangzhou, P.R. China}
\email{jiaxuanyao@126.com}
\date{}
\begin{document}
\begin{abstract}
For every untwisted affine Lie superalgebra, we give an irreducibility
criterion for a family of smooth induced modules. This extends our
earlier result for affine $\mathfrak{osp}(1|2)$. We also characterize
the subalgebras that give rise to irreducible modules in this family
and determine when two such modules are isomorphic.
\end{abstract}

\maketitle

\section{Introduction}\label{sec:introduction}

For an untwisted affine Lie superalgebra $\ghat$, smooth modules of
level $\kappa$ are precisely the weak modules for the universal affine
vertex superalgebra $V^\kappa(\g)$. At a noncritical level the Sugawara
construction gives a Virasoro action on each such module \cite{Kac1998}.

Examples include integrable highest weight modules
\cite{RaoFutorny2009,KW1994,KW2001}, highest weight and relaxed highest
weight modules for affine $\osp(1|2)$ \cite{CHT2024,Wood2020} and Whittaker modules
for $\widehat{\slie}_2$ \cite{ALZ2016}. For other
constructions, see \cite{FGXZ2025,NXZ2024}.

For $\widehat{\slie}_2$, Futorny, Guo, Xue and Zhao \cite{FGXZ2025}
prescribed separate bounds for the indices of $e(m)$ and $f(m)$.
In \cite{DGWY} we constructed a family of smooth induced modules for
untwisted affine Lie superalgebras and studied their structure for
affine $\osp(1|2)$. Here we give a general irreducibility criterion
and determine when two irreducible modules in this family are isomorphic.

Let $\g$ be a finite-dimensional simple Lie algebra or a basic classical
simple Lie superalgebra (see Appendix~\ref{app:roots}). Let $\h$ be a
Cartan subalgebra of $\g_{\bar0}$ and $\Delta$ the root system of $\g$
relative to $\h$. Fix a nondegenerate even supersymmetric invariant
bilinear form $(\cdot,\cdot)$ on $\g$ and write $a(m)=a\otimes t^m$.
Following \cite[\S2.2]{DGWY}, choose integers $N_\alpha$, $\alpha\in\Delta$, such that
\begin{equation}\label{eq:S}
 S=(\h\otimes\C[t])\oplus\C K\oplus
 \bigoplus_{\alpha\in\Delta}\g_\alpha\otimes t^{N_\alpha+1}\C[t]
\end{equation}
is a Lie subsuperalgebra of $\ghat$. For an even Lie superalgebra
homomorphism $\varphi\colon S\to\C_{\bar0}$, let $\C_\varphi$ be the
corresponding one-dimensional even $S$-module. Set
\[
 \Mhat(\varphi)=U(\ghat)\otimes_{U(S)}\C_\varphi,\qquad
 u=1\otimes1,\qquad \kappa=\varphi(K).
\]

For $\alpha\in\Delta$ define $h_\alpha\in\h$ by $(h_\alpha,h)=\alpha(h)$
for $h\in\h$. Set $N(\alpha)=N_\alpha+N_{-\alpha}+1$ and
$N=\max_{\alpha\in\Delta}N(\alpha)$. We assume $N(\alpha)\ge1$
for all $\alpha\in\Delta$.

\Needspace{5\baselineskip}
For $\slie_2$ and $\osp(1|2)$, take the standard Cartan generator $h$ with $(h,h)=2$.
For $\g=\slie_2$, $\Mhat(\varphi)$ is irreducible if and only if
$\kappa\ne-2$ and $\varphi(h(N))\ne0$ \cite[Theorem~1.1]{FGXZ2025}.
For $\g=\osp(1|2)$ with positive roots $\alpha,2\alpha$, the criterion
is $N(\alpha)=N(2\alpha)$, $\kappa\ne-\tfrac32$ and
$\varphi(h(N))\ne0$ \cite[Proposition~2.4 and Theorem~3.14]{DGWY}.

In general, the integers $N(\alpha)$ need not be equal.
For $\slie(2|1)$, Example~\ref{ex:sl21} gives an irreducible module with
$N(\alpha)=1$ for the even roots and $N(\alpha)=2$ for the odd roots.
Brackets of opposite root vectors in $S$ force $\varphi(h_\alpha(j))=0$
for $j>N(\alpha)$. This leads us to consider $\varphi(h_\alpha(N(\alpha)))$
for each root $\alpha$.
Let $h^\vee$ be the dual Coxeter number relative to $(\cdot,\cdot)$.

\begin{maintheorem}[Theorem~\ref{thm:main}]\label{thm:A}
$\Mhat(\varphi)$ is irreducible iff $\kappa\ne-h^\vee$ and
$\varphi(h_\alpha(N(\alpha)))\ne0$ for all $\alpha\in\Delta$.
\end{maintheorem}

For fixed $S$, can these nonvanishing conditions hold simultaneously?
For $j=N(\alpha)$, the functional $h\mapsto\varphi(h(j))$ must vanish
on the span of the $h_\beta$ with $N(\beta)<j$.

\begin{maintheorem}[Corollary~\ref{cor:exist}]\label{thm:B}
Fix $S$ and $\kappa\ne-h^\vee$. There exists an irreducible module
$\Mhat(\varphi)$ of level $\kappa$ induced from $S$ if and only if
\[
 h_\alpha\notin
 \Span_{\C}\{h_\beta\mid\beta\in\Delta,\ N(\beta)<N(\alpha)\}
 \quad\text{for every }\alpha\in\Delta .
\]
\end{maintheorem}

Since $h_{2\alpha}=2h_\alpha$, this recovers the equality
$N(\alpha)=N(2\alpha)$ for $\osp(1|2)$. More generally, a function
$\sigma\colon\Delta\to\Z_{>0}$ occurs as $\alpha\mapsto N(\alpha)$ for an
irreducible module if and only if each set $\{\alpha\in\Delta\mid
\sigma(\alpha)\le k\}$ is the intersection of $\Delta$ with a linear
subspace of $\h^*$ (Propositions~\ref{prop:subspaces} and~\ref{prop:realise}).

How much of $(S,\varphi)$ can one recover from an irreducible module
$\Mhat(\varphi)$? The level and the values $\varphi(h(j))$ for $j>0$
are invariants. For an even root $\alpha$ and $0\ne a\in\g_\alpha$,
$a(m)$ acts injectively exactly for $m\le N_\alpha$. For an odd root
$\beta$, the module determines $N(\beta)$, but $N_\beta$ may change.

In Example~\ref{ex:sl21}, replacing $u$ by $E_{32}(1)E_{31}(1)u$
interchanges the bounds $0$ and $1$ in each pair of opposite odd roots.
The new vector is even and has a different $\h(0)$-weight.
Theorem~\ref{thm:iso-hat} gives the full isomorphism criterion.

The rest of the paper is organized as follows. In Section~\ref{sec:pre}
we use convex separation to construct an additive map $\eta$ on the
lattice of $\widetilde{\h}$-weights. A root vector $a(m)\in S$ of
weight $\xi$ may have $m<0$, but its degree $m+\eta(\xi)$ is positive.
In Section~\ref{sec:hat} we use this grading to find singular vectors,
prove Theorems~\ref{thm:A} and~\ref{thm:B} and treat the associated
Takiff modules. In Section~\ref{sec:extended} we adjoin the degree derivation.
The induced module is then reducible. Each quotient by $\Omega-\lambda$
satisfies the criterion in Theorem~\ref{thm:A}, where $\Omega$ is the
affine Casimir operator. Theorem~\ref{thm:iso-tilde} treats isomorphisms
at noncritical levels. We leave the classification of irreducible
quotients at the critical level to a separate paper.

Throughout, all vector spaces and algebras are over $\C$.
Modules and submodules over a superalgebra are $\Z_2$-graded,
where $\Z_2=\{\bar0,\bar1\}$, and module homomorphisms are even.
We denote the parity of a homogeneous element $a$ by $|a|$,
the universal enveloping superalgebra of $\mathfrak a$ by
$U(\mathfrak a)$ and the one-dimensional even abelian Lie
superalgebra by $\C_{\bar0}$.

\Needspace{12\baselineskip}
\section{Preliminaries}\label{sec:pre}

\subsection{Lie superalgebras and their root systems}\label{sec:roots}

We recall some basic facts about Lie superalgebras \cite{Kac1977}.
For an axiomatic characterization of affine Lie superalgebras, see
Darehgazani, Shirnejad and Yousofzadeh \cite{DSY}.

A Lie superalgebra $\g=\g_{\bar0}\oplus\g_{\bar1}$ is a $\Z_2$-graded
vector space with a bilinear bracket satisfying
$[\g_i,\g_j]\subseteq\g_{i+j}$ for $i,j\in\Z_2$ and
\[
 \begin{aligned}
 [a,b]&=-(-1)^{|a||b|}[b,a],\\
 [a,[b,c]]&=[[a,b],c]+(-1)^{|a||b|}[b,[a,c]]
 \end{aligned}
\]
for homogeneous $a,b,c\in\g$. Thus $\g_{\bar0}$ is a Lie algebra acting
on $\g_{\bar1}$ by the bracket.

A finite-dimensional simple Lie superalgebra is called \emph{basic classical}
if $\g_{\bar0}$ is reductive and $\g$ admits a nondegenerate even
supersymmetric invariant bilinear form $(\cdot,\cdot)$. Thus
$(\g_{\bar0},\g_{\bar1})=0$ and, for homogeneous $a,b,c\in\g$,
\[
 (a,b)=(-1)^{|a||b|}(b,a),\qquad ([a,b],c)=(a,[b,c]).
\]
We include ordinary simple Lie algebras by taking $\g_{\bar1}=0$.
The classification for $\g_{\bar1}\ne0$ is recalled in Appendix~\ref{app:roots}.

Fix a Cartan subalgebra $\h$ of $\g_{\bar0}$. For a $\g$-module $M$ and
$\lambda\in\h^*$, let
\[
 M_\lambda=\{v\in M\mid hv=\lambda(h)v\text{ for all }h\in\h\}.
\]
We call $M$ an $\h$-weight module if $M=\bigoplus_{\lambda\in\h^*}M_\lambda$.
The nonzero weights of the adjoint module form the root system $\Delta$
of $\g$ relative to $\h$ (see also \cite[\S2]{Yousofzadeh}). Thus
\[
 \g=\h\oplus\bigoplus_{\alpha\in\Delta}\g_\alpha,\qquad
 \g_\alpha=\{x\in\g\mid [h,x]=\alpha(h)x\text{ for all }h\in\h\}.
\]
Here $\g_0=\h$, and $\Delta_{\bar0}$ and $\Delta_{\bar1}$ consist of the
nonzero weights of $\g_{\bar0}$ and $\g_{\bar1}$, respectively.

By invariance, $(\g_\alpha,\g_\beta)=0$ if $\alpha+\beta\ne0$. Hence the
restriction of $(\cdot,\cdot)$ to $\h$ is nondegenerate. For each
$\lambda\in\h^*$ there is a unique $h_\lambda\in\h$ such that
$(h_\lambda,h)=\lambda(h)$ for all $h\in\h$. The induced form on $\h^*$ is
\[
 (\lambda,\mu)=(h_\lambda,h_\mu)\qquad(\lambda,\mu\in\h^*).
\]
For $a\in\g_\alpha$ and $b\in\g_{-\alpha}$ we have
$([a,b],h)=(a,[b,h])=\alpha(h)(a,b)$ for all $h\in\h$. Thus
\[
 [a,b]=(a,b)h_\alpha\qquad(a\in\g_\alpha,\ b\in\g_{-\alpha}).
\]

Recall that $\psl(n|n)=\slie(n|n)/\C I$. In $\psl(2|2)$ the images of
distinct off-diagonal matrix units can have the same $\h$-weight.
To distinguish them we use the action of all diagonal matrices.
Set $\widetilde{\h}=\h$ unless
$\g=\psl(n|n)$, $n\ge2$. In that case let $\mathfrak d$ be the
space of diagonal matrices in $\mathfrak{gl}(n|n)$ and take
\[
 \widetilde{\h}=\mathfrak d/\C I\subseteq\mathfrak{pgl}(n|n),
 \qquad \h=\{h\in\widetilde{\h}\mid\str h=0\}.
\]
Since $\psl(n|n)$ is an ideal of $\mathfrak{pgl}(n|n)$,
$\widetilde{\h}$ acts on $\g$ by the bracket.

Let $\Phi\subseteq\widetilde{\h}^{*}$ be the set of nonzero weights
of $\g$ under the action of $\widetilde{\h}$. For $\beta\in\widetilde{\h}^{*}$ write
\[
 \g[\beta]=\{x\in\g\mid [h,x]=\beta(h)x
            \text{ for all }h\in\widetilde{\h}\}.
\]
For $\psl(n|n)$ write $\overline E_{ij}$ for the image of $E_{ij}$.
The difference $\eps_i-\eps_j$ takes the value $d_i-d_j$ on the
class of $\operatorname{diag}(d_1,\ldots,d_{2n})$, independently
of the representative. Thus
\[
 \left\{
 \begin{alignedat}{3}
 &\Phi=\{\eps_i-\eps_j\mid 1\le i\ne j\le 2n\},\quad
 &&\g[\eps_i-\eps_j]=\C\overline E_{ij},\quad
 &&\text{if }\g=\psl(n|n),\\
 &\Phi=\Delta,
 &&\g[\alpha]=\g_\alpha,
 &&\text{otherwise}.
 \end{alignedat}
 \right.
\]
In either case we obtain the weight decomposition
\[
 \g=\h\oplus\bigoplus_{\beta\in\Phi}\g[\beta],
 \qquad \g[0]=\h,\qquad \dim\g[\beta]=1\quad(\beta\in\Phi).
\]
Restricting the weights to $\h$ gives
$\Delta=\{\beta|_{\h}\mid\beta\in\Phi\}$ and
\[
 \g_\alpha=\bigoplus_{\beta\in\Phi,\ \beta|_{\h}=\alpha}
 \g[\beta]\qquad(\alpha\in\Delta).
\]

For an odd root $\alpha$ one may have $(\alpha,\alpha)=0$.
We equip the real vector space $V=(\Z\Phi)\otimes_\Z\R$ with an auxiliary
positive definite inner product $\langle\cdot,\cdot\rangle$ and write
$\|\alpha\|^2=\langle\alpha,\alpha\rangle$. For an ordinary simple Lie
algebra we average any Euclidean inner product on $V$ over the Weyl group.

For $\g_{\bar1}\ne0$ we use the root coordinates of
\cite[\S2.5.4]{Kac1977} and \cite[\S\S VI--VIII]{SVJ}.
All signs are independent. An empty index range gives the empty set.

\Needspace{8\baselineskip}
\noindent\textbf{Type $A$.}
Let $r,s$ be the sizes of the two diagonal blocks, so that
$\g=\slie(r|s)$ for $r\ne s$ and $\g=\psl(r|r)$ for $r=s\ge2$.
Number the diagonal entries consecutively and set $\delta_k=\eps_{r+k}$
for $1\le k\le s$. The nonzero even and odd weights are
\[
 \begin{aligned}
 \Phi_{\bar0}&=\{\eps_i-\eps_j\mid i\ne j\}
              \cup\{\delta_k-\delta_l\mid k\ne l\},\\
 \Phi_{\bar1}&=\{\pm(\eps_i-\delta_k)\mid 1\le i\le r,\ 1\le k\le s\}.
 \end{aligned}
\]
Here $1\le i,j\le r$ and $1\le k,l\le s$. Restriction to $\h$ gives
$\Delta_{\bar0}$ and $\Delta_{\bar1}$, respectively. Only for $r=s=2$ do
distinct weights have the same restriction. The eight odd weights then
give four odd roots of multiplicity two \cite[\S2.1]{KMP}.

Take the coordinate functions $\eps_1,\ldots,\eps_{r+s}$ on diagonal
matrices as an orthonormal basis of their real span. Their differences
span the hyperplane
\[
 \Bigl\{\sum_{i=1}^{r+s}a_i\eps_i\ \Bigm|\ a_i\in\R,\
                  \sum_{i=1}^{r+s}a_i=0\Bigr\}.
\]
The supertrace $\sum_{i=1}^r\eps_i-\sum_{k=1}^s\delta_k$ spans the kernel
of restriction to diagonal matrices of supertrace zero. Its coefficients
sum to $r-s$. Thus restriction is injective on the
hyperplane if $r\ne s$. If $r=s$, the kernel lies in the hyperplane,
so we retain the differences as $\widetilde{\h}$-weights.
In either case $V$ is identified with this Euclidean hyperplane. Hence
\[
 \langle\eps_i-\eps_j,\eps_k-\eps_l\rangle
    =\delta_{ik}-\delta_{il}-\delta_{jk}+\delta_{jl}
    \qquad(1\le i,j,k,l\le r+s).
\]

\smallskip
\noindent\textbf{Types $B$, $C$ and $D$.}
For $\osp(M|2n)$ set $r=\lfloor M/2\rfloor$. The nonzero weights of the
natural modules for the orthogonal and symplectic factors are $\pm\eps_i$
and $\pm\delta_k$, respectively. Take $\eps_1,\ldots,\eps_r,\delta_1,\ldots,\delta_n$
as an orthonormal basis of $V$. For $M=2r$ we have
\[
 \begin{aligned}
 \Delta_{\bar0}&=\{\pm\eps_i\pm\eps_j\mid i<j\}
       \cup\{\pm\delta_k\pm\delta_l\mid k<l\}\cup\{\pm2\delta_k\},\\
 \Delta_{\bar1}&=\{\pm\eps_i\pm\delta_k\}.
 \end{aligned}
\]
Here $1\le i,j\le r$ and $1\le k,l\le n$. For $M=2r+1$ add
$\{\pm\eps_i\}$ to $\Delta_{\bar0}$ and $\{\pm\delta_k\}$ to $\Delta_{\bar1}$.
The latter roots come from the zero weight of the natural
$\mathfrak{so}_{2r+1}$-module. For $B(0,n)=\osp(1|2n)$ the even roots
are $\pm2\delta_k$ and $\pm\delta_k\pm\delta_l$ ($k<l$), and the odd
roots are $\pm\delta_k$. For type $C(n)$ take $M=2$ and use $n-1$
symplectic coordinates.

\smallskip
\noindent\textbf{Exceptional types.}
For $D(2,1;\alpha)$ take $\eps_1,\eps_2,\eps_3$ to be orthonormal.
The roots are independent of $\alpha$ in these coordinates and are given by
\[
 \Delta_{\bar0}=\{\pm2\eps_i\mid 1\le i\le3\},\qquad
 \Delta_{\bar1}=\{\pm\eps_1\pm\eps_2\pm\eps_3\}.
\]
For $F(4)$ take $\eps_1,\eps_2,\eps_3,\delta$ to be orthonormal.
With $1\le i,j\le3$ we have
\[
 \begin{aligned}
 \Delta_{\bar0}&=\{\pm\eps_i\}\cup\{\pm\eps_i\pm\eps_j\mid i<j\}
                   \cup\{\pm\delta\},\\
 \Delta_{\bar1}&=\{\tfrac12(\pm\delta\pm\eps_1\pm\eps_2\pm\eps_3)\}.
 \end{aligned}
\]
For $G(3)$ take unit vectors $\eps_1,\eps_2$ with
$\langle\eps_1,\eps_2\rangle=-1/2$ and a unit vector $\delta$ orthogonal
to their span. Then $\eps_3=-\eps_1-\eps_2$ is also a unit vector and
$\langle\eps_i,\eps_j\rangle=-1/2$ for $i\ne j$. The roots are
\[
 \begin{aligned}
 \Delta_{\bar0}&=\{\pm\eps_i\}\cup\{\eps_i-\eps_j\mid i\ne j\}
                   \cup\{\pm2\delta\},\\
 \Delta_{\bar1}&=\{\pm\delta\}\cup\{\pm\delta\pm\eps_i\}.
 \end{aligned}
\]

In each case the Weyl group of $\g_{\bar0}$ preserves
$\langle\cdot,\cdot\rangle$. For $G(3)$ the Weyl group of $\mathfrak g_2$
acts by symmetries of the regular hexagon with vertices $\pm\eps_i$,
and the other factor acts by sign changes of $\delta$. In the other cases with $\g_{\bar1}\ne0$,
the Weyl group acts by signed permutations of the coordinates.

\Needspace{8\baselineskip}
\subsection{Affine Lie superalgebras and Sugawara operators}

For $a\in\g$, a subspace $\mathfrak a\subseteq\g$ and $m\in\Z$,
write $a(m)=a\otimes t^m$ and $\mathfrak a(m)=\mathfrak a\otimes t^m$.
The untwisted affine Lie superalgebra
\[
 \ghat=(\g\otimes\C[t,t^{-1}])\oplus\C K
\]
is the one-dimensional central extension with bracket
\begin{equation}\label{eq:aff}
 [a(m),b(n)]=[a,b](m+n)+m\delta_{m+n,0}(a,b)K,\qquad [K,\ghat]=0 .
\end{equation}
Here $K$ is even. Adjoining the even derivation $d=t\frac{d}{dt}$ gives
\[
 \gtilde=\ghat\oplus\C d,\qquad
 [d,a(m)]=m a(m),\qquad [d,K]=0 .
\]
We use the normalization
$\str_\g(\ad a\,\ad b)=2h^\vee(a,b)$.
A $\ghat$-module or a $\gtilde$-module $V$ is called \textbf{smooth} if for any $v\in V$
there exists $n\in\Z_{>0}$ such that $(\g\otimes t^n\C[t])v=0$.

Let $\{a_i\}$ be a homogeneous basis of $\g$ consisting of a basis of
$\h$ and root vectors, and let $\{a^i\}$ be its right dual basis, so
that $(a_i,a^j)=\delta_{ij}$. Recall the quadratic Sugawara operators
\[
 T(m)=\sum_i(-1)^{|a_i|}\sum_{j\in\Z}
             \normalorder{a_i(j)a^i(m-j)},\qquad m\in\Z,
\]
where for homogeneous $a,b$,
\[
 \normalorder{a(m)b(n)}=
 \begin{cases}
  a(m)b(n),&m<0,\\
  (-1)^{|a||b|}b(n)a(m),&m\ge0 .
 \end{cases}
\]
On any smooth $\ghat$-module of level $\kappa$ these operators are
well defined and satisfy \cite[\S5.7]{Kac1998}
\begin{equation}\label{eq:sug}
 [T(m),a(n)]=-2(\kappa+h^\vee)n\,a(m+n),
 \qquad a\in\g,\quad m,n\in\Z .
\end{equation}

Since $[d,T(m)]=mT(m)$, it follows from \eqref{eq:sug} that the
affine Casimir operator
\[
 \Omega=2(\kappa+h^\vee)d+T(0)
\]
commutes with $\gtilde$ on every smooth $\gtilde$-module of level
$\kappa$.

\subsection{Induced modules and the Takiff superalgebra}\label{subsec:induced}\label{subsec:takiff}

To construct the smooth modules $\Mhat(\varphi)$, fix integers
$N_\alpha$ with $N(\alpha)=N_\alpha+N_{-\alpha}+1\ge1$ for all
$\alpha\in\Delta$. Set $N=\max_{\alpha\in\Delta}N(\alpha)$ and
let $S$ be as in \eqref{eq:S}.
By \eqref{eq:aff}, $S$ is a Lie subsuperalgebra of
$\ghat$ if and only if
\begin{equation}\label{eq:closed}
 N_{\alpha+\beta}\le N_\alpha+N_\beta+1
 \qquad(\alpha,\beta,\alpha+\beta\in\Delta,\ [\g_\alpha,\g_\beta]\ne0).
\end{equation}
Assume \eqref{eq:closed} and let $\varphi\colon S\to\C_{\bar0}$ be
an even Lie superalgebra homomorphism. Since
$[\h(0),\g_\alpha(m)]=\g_\alpha(m)$, we have
$\varphi(a(m))=0$ for $a\in\g_\alpha$ and $m>N_\alpha$.
If $a\in\g_\alpha$, $b\in\g_{-\alpha}$ and $(a,b)=1$, then
\[
 [a(N_\alpha+1),b(N_{-\alpha}+i)]=h_\alpha(N(\alpha)+i)
 \qquad(i\ge1).
\]
It follows that
\begin{equation}\label{eq:tail}
 \varphi(h_\alpha(j))=0\qquad(\alpha\in\Delta,\ j>N(\alpha)).
\end{equation}
Conversely, any linear map on $S$ vanishing on the root vectors of
$S$ and satisfying \eqref{eq:tail} is an even Lie superalgebra
homomorphism. Indeed, the above brackets span the Cartan part of
$[S,S]$ and no central term occurs.

Let $\C_\varphi$ be the one-dimensional even $S$-module on which
$a$ acts as $\varphi(a)$ for $a\in S$. Set
\[
 \Mhat(\varphi)=U(\ghat)\otimes_{U(S)}\C_\varphi,\qquad
 u=1\otimes1,\qquad \kappa=\varphi(K).
\]
Since the $h_\alpha$ span $\h$, \eqref{eq:tail} gives $h(j)u=0$
for $h\in\h$ and $j>N$. Also $a(m)u=0$ for $a\in\g_\alpha$ and
$m>N_\alpha$. Thus $\g\otimes t^n\C[t]$ annihilates $u$ for all
sufficiently large $n$. By \eqref{eq:aff}, the same holds for each
vector of $\Mhat(\varphi)$. Hence $\Mhat(\varphi)$ is a smooth
$\ghat$-module of level $\kappa$.

We also consider the induced $\gtilde$-module
\[
 \Mtilde(\varphi)=U(\gtilde)\otimes_{U(S)}\C_\varphi
 \cong U(\gtilde)\otimes_{U(\ghat)}\Mhat(\varphi).
\]
By the super-PBW theorem, $\Mtilde(\varphi)\cong\C[d]\otimes\Mhat(\varphi)$
as vector spaces. For $a\in\g$, $m\in\Z$, $j\ge0$ and $v\in\Mhat(\varphi)$,
\[
 a(m)(d^j\otimes v)=(d-m)^j\otimes a(m)v,\qquad
 d(d^j\otimes v)=d^{j+1}\otimes v .
\]
Thus $\Mtilde(\varphi)$ is smooth of level $\kappa$ and is generated by
$1\otimes u$.

We next relate $\Mhat(\varphi)$ to a module over a Takiff superalgebra.
For this, assume that $N_\alpha\ge-1$ for all $\alpha\in\Delta$.
Then $S\subseteq\ghat_{\ge0}=\g[t]\oplus\C K$ and $N_\alpha\le N$.
Let $\p_N$ be the image of $S\cap\g[t]$ in the Takiff superalgebra
\[
 T_N(\g)=\g\otimes\C[t]/(t^{N+1}).
\]
By \eqref{eq:tail}, the restriction of $\varphi$ to $S\cap\g[t]$
induces an even Lie superalgebra homomorphism
$\psi\colon \p_N\to\C_{\bar0}$. Consider the $T_N(\g)$-module
\[
 W_N(\psi)=U(T_N(\g))\otimes_{U(\p_N)}\C_\psi .
\]
Since $\g\otimes t^{N+1}\C[t]$ is an ideal of $\ghat_{\ge0}$
annihilating $u$, it also annihilates $U(\ghat_{\ge0})u$.
Thus the action of $\g[t]$ on $U(\ghat_{\ge0})u$ factors through
$T_N(\g)$. Let $K$ act on $W_N(\psi)$ as $\kappa$. By the super-PBW
theorem, the assignment $u\mapsto 1\otimes1$ extends to an isomorphism
$U(\ghat_{\ge0})u\cong W_N(\psi)$ of $\ghat_{\ge0}$-modules.
Induction in stages now gives the $\ghat$-module isomorphism
\begin{equation}\label{eq:takiff}
 \Mhat(\varphi)\cong U(\ghat)\otimes_{U(\ghat_{\ge0})}W_N(\psi),
 \qquad u\longmapsto 1\otimes(1\otimes1).
\end{equation}

\Needspace{8\baselineskip}
\subsection{Gradings and reducibility}\label{sec:grading}

We return to arbitrary integers $N_\alpha$ satisfying \eqref{eq:closed}
and $N(\alpha)\ge1$. 
We use the notation of Section~\ref{sec:roots}.
For $\beta\in\Phi$ with $\beta|_{\h}=\alpha$, we write
$h_\beta=h_\alpha$, $N_\beta=N_\alpha$ and $N(\beta)=N(\alpha)$.

In $\psl(2|2)$, $d_1+d_2=d_3+d_4$ on $\h$. Thus
$\alpha=(\eps_1-\eps_3)|_{\h}=(\eps_4-\eps_2)|_{\h}$ and
\[
 \g_\alpha=\g[\eps_1-\eps_3]\oplus\g[\eps_4-\eps_2]
           =\C\overline E_{13}\oplus\C\overline E_{42}.
\]
The two lines have distinct $\widetilde{\h}$-weights
\cite[\S2.1]{KMP} and the same bound $N_\alpha$.

We seek an additive map on $\Z\Phi$ whose value at $\beta\in\Phi$ shifts
the loop degree of $a(m)$, $0\ne a\in\g[\beta]$, so that the new degree
is positive whenever $m>N_\beta$.

For $\psl(n|n)$ with $n\ge3$ all root spaces are one-dimensional,
yet $\Z\Delta$ need not admit such a map. Take the bounds $-2$, $2$
and $0$ on the upper right, lower left and diagonal blocks, respectively.
Block multiplication gives \eqref{eq:closed} and $N(\alpha)=1$ for all roots.
The weights $\beta_i=\eps_i-\eps_{n+i}$, $1\le i\le n$, sum to zero
on $\h$ but not on $\widetilde{\h}$. For $m=-1$ the shift at each $\beta_i$
would have to exceed $1$, which is impossible for an additive map on $\Z\Delta$.

The form pairs only opposite weights, by invariance for $\Phi=\Delta$
and by the supertrace form for $\psl(n|n)$. Fix a positive system
$\Phi^+$. For each even $\alpha\in\Phi^+$ choose $e_\alpha,f_\alpha$
of weights $\alpha,-\alpha$, and for each odd $\beta\in\Phi^+$
choose $x_\beta,y_\beta$ of weights $\beta,-\beta$, respectively.
With the following normalization, invariance gives
\[
 \begin{aligned}
 (e_\alpha,f_\alpha)&=1,&
 [e_\alpha,f_\alpha]&=-[f_\alpha,e_\alpha]=h_\alpha,\\
 (x_\beta,y_\beta)&=1,&
 [x_\beta,y_\beta]&=\phantom{-}[y_\beta,x_\beta]=h_\beta .
 \end{aligned}
\]
Let $|\alpha|$ be the parity of $\g[\alpha]$. Pairing opposite weights in $\str_\g(\ad h\,\ad h')$ gives
\begin{equation}\label{eq:trace}
 \sum_{\alpha\in\Phi^+}(-1)^{|\alpha|}\alpha(h)\alpha(h')
    =h^\vee(h,h')\qquad(h,h'\in\h).
\end{equation}

For the inner product $\langle\cdot,\cdot\rangle$ of Section~\ref{sec:roots},
we claim that for all $\mu,\nu\in\Phi$,
\begin{equation}\label{eq:neg}
 \mu+\nu\ne0,\quad \langle\mu,\nu\rangle<0
 \quad\Longrightarrow\quad [\g[\mu],\g[\nu]]\ne0.
\end{equation}
Let $\mu,\nu\in\Phi$ satisfy the two conditions in \eqref{eq:neg}.
In type $A$, write $\mu=\eps_i-\eps_j$ and $\nu=\eps_k-\eps_l$.
Exactly one of $j=k$ and $i=l$ holds, so $[E_{ij},E_{kl}]$ is a nonzero
multiple of an off-diagonal matrix unit.

In the remaining types, suppose first that at least one weight, say
$\mu$, is even. Since the reflection in $\mu$ is orthogonal,
the $\slie_2$-weight of $\g[\nu]$ for the triple associated with
$\mu$ is $2\langle\mu,\nu\rangle/\|\mu\|^2<0$.
In a finite-dimensional $\slie_2$-module the raising operator is
injective on each negative weight space. This proves \eqref{eq:neg}
in this case.

\Needspace{5\baselineskip}
Suppose now that both weights are odd. We first check that
$\gamma=\mu+\nu$ is an even root.
\begin{enumerate}[label=(\roman*),leftmargin=2.4em,itemsep=3pt,topsep=4pt]
\item For $\osp(M|2n)$ the odd roots have the form $\pm\eps_i\pm\delta_k$,
with $\pm\delta_k$ also allowed for odd $M$. A negative inner product
forces a cancellation, and the nonzero sum is a root of the orthogonal
or symplectic factor.
\item For $D(2,1;\alpha)$ the odd roots are $\pm\eps_1\pm\eps_2\pm\eps_3$.
Exactly two signs differ, so the sum is $\pm2\eps_i$. For $F(4)$ the
odd roots are $\tfrac12(\pm\delta\pm\eps_1\pm\eps_2\pm\eps_3)$.
Exactly three signs differ, so the sum is $\pm\eps_i$ or $\pm\delta$.
\item For $G(3)$ write the two roots as $\pm\delta+w$ with
$w\in\{0,\pm\eps_1,\pm\eps_2,\pm\eps_3\}$. Negativity forces opposite
signs of $\delta$ and excludes equal nonzero $w$'s. The nonzero
sum is $\pm\eps_i$ or $\eps_i-\eps_j$ with $i\ne j$.
\end{enumerate}
Since $\|\gamma\|^2=\langle\gamma,\mu\rangle+\langle\gamma,\nu\rangle>0$,
we may interchange $\mu$ and $\nu$ so that
$\langle\gamma,\mu\rangle>0$. Applying the even case to $-\gamma$
and $\mu$ gives $[\g[-\gamma],\g[\mu]]=\g[-\nu]$.
By invariance of $(\cdot,\cdot)$,
\[
 0\ne\bigl([\g[-\gamma],\g[\mu]],\g[\nu]\bigr)
   =\bigl(\g[-\gamma],[\g[\mu],\g[\nu]]\bigr).
\]
This proves \eqref{eq:neg} in all cases.

The bounds for $\pm\alpha$ require the shift at $\alpha$ to lie in
$(-N_\alpha-1,N_{-\alpha}+1)$.

\begin{lemma}\label{lem:grading}
There exists an additive map $\eta\colon\Z\Phi\to\R$ such that, for every $\alpha\in\Phi$,
\[
 \eta(\alpha)\notin\Z \quad\text{and}\quad N_\alpha+1+\eta(\alpha)>0.
\]
\end{lemma}
\begin{proof}
We first claim that if $\alpha_1,\ldots,\alpha_s\in\Phi$, $s\ge1$, and
$\sum_k\alpha_k=0$, then $\sum_k(N_{\alpha_k}+1)>0$.
Suppose the claim is false. Choose a sequence $\alpha_1,\ldots,\alpha_s\in\Phi$
of least positive length $s$ such that $\sum_k\alpha_k=0$ and
$\sum_k(N_{\alpha_k}+1)\le0$.
Since each $\|\alpha_k\|^2>0$, expanding $0=\|\sum_k\alpha_k\|^2$
gives $\langle\alpha_i,\alpha_j\rangle<0$ for some $i<j$.
If $\alpha_j=-\alpha_i$, then
\[
 \sum_{k\ne i,j}\alpha_k=0,\qquad
 \sum_{k\ne i,j}(N_{\alpha_k}+1)
 =\sum_{k=1}^s(N_{\alpha_k}+1)-\bigl(N(\alpha_i)+1\bigr)<0.
\]
The remaining sequence is nonempty and has length $s-2$, contradicting minimality.

Hence $\alpha_i+\alpha_j\ne0$. By \eqref{eq:neg},
$[\g[\alpha_i],\g[\alpha_j]]\ne0$, so $\alpha_i+\alpha_j\in\Phi$.
Replacing $\alpha_i$ and $\alpha_j$ by their sum and using \eqref{eq:closed}, we obtain
\[
 \sum_{k\ne i,j}\alpha_k+(\alpha_i+\alpha_j)=0,\qquad
 \sum_{k\ne i,j}(N_{\alpha_k}+1)+(N_{\alpha_i+\alpha_j}+1)
 \le\sum_{k=1}^s(N_{\alpha_k}+1)\le0.
\]
This gives a counterexample of length $s-1$, a contradiction. The claim follows.

Let $C$ be the convex hull of the points $(\alpha,N_\alpha+1)$, $\alpha\in\Phi$, in $V\oplus\R$.
Suppose that $0\in C$. Choose $s\ge1$ minimal such that
\[
 \sum_{i=1}^s\lambda_i(\alpha_i,N_{\alpha_i}+1)=0,\qquad
 \sum_{i=1}^s\lambda_i=1,
\]
where $\alpha_i\in\Phi$ and $\lambda_i>0$ for all $i$.
These points are affinely independent, since otherwise we could vary the
coefficients along an affine dependence until one vanishes while the others
remain nonnegative. Thus the system has a unique solution. In a $\Z$-basis
of $\Z\Phi$ the system has integer coefficients, so each $\lambda_i$ is
rational. Clearing denominators gives positive integers $m_1,\ldots,m_s$
such that
\[
 \sum_{i=1}^s m_i\alpha_i=0,\qquad
 \sum_{i=1}^s m_i(N_{\alpha_i}+1)=0.
\]
Repeating each $\alpha_i$ exactly $m_i$ times contradicts the claim.
Hence $0\notin C$.

Since $C$ is compact and convex, the strict separation theorem gives
a linear functional $L$ on $V\oplus\R$ that is positive on $C$.
Set $f(\xi)=L(\xi,0)$ and $b=L(0,1)$. By linearity,
$L(\xi,t)=f(\xi)+bt$, so
\[
 f(\alpha)+b(N_\alpha+1)>0\qquad(\alpha\in\Phi).
\]
Adding the inequalities for $\alpha$ and $-\alpha$ yields
$b(N(\alpha)+1)>0$, so $b>0$. Hence $N_\alpha+1+f(\alpha)/b>0$
for all $\alpha\in\Phi$. Choose a linear functional $\ell$ nonzero on
each $\alpha\in\Phi$. Since $\Phi$ is finite, for all sufficiently small
$t>0$ the additive map $\eta=(f/b+t\ell)|_{\Z\Phi}$ satisfies the same
strict inequalities and takes no integral value on $\Phi$.
\end{proof}

Fix such an $\eta$. For $0\ne a\in\g[\alpha]$, $\alpha\in\Phi$,
and $0\ne h\in\h$, set
\begin{equation}\label{eq:deg}
 \deg a(m)=m+\eta(\alpha),\qquad \deg h(j)=j,\qquad \deg K=0.
\end{equation}
Additivity of $\eta$ makes \eqref{eq:deg} a grading. The central
term in \eqref{eq:aff} occurs only for opposite indices and
opposite $\widetilde{\h}$-weights.
Let $\mathfrak n$ be the sum of the positive degree spaces.
For $m>N_\alpha$ we have $\deg a(m)>0$, so
$S=\C K\oplus\h(0)\oplus(S\cap\mathfrak n)$.
Since $\eta(\alpha)\notin\Z$, no root current has degree zero.
The inequality in Lemma~\ref{lem:grading} for $-\alpha$ gives
$\eta(\alpha)<N_{-\alpha}+1$, and hence
\begin{equation}\label{eq:positive}
 \deg a(m)\le N_\alpha+\eta(\alpha)<N(\alpha)\le N
 \qquad(m\le N_\alpha).
\end{equation}
Thus $N-\deg X>0$ for every PBW generator $X$ in \eqref{eq:PBW}.
In Lemma~\ref{lem:sing} we use this quantity as the true height of $X$.

The real degree determines which currents belong to $\mathfrak n$.
To detect reducibility we also use the grading by $\widetilde{\h}$-weights.
For $0\ne a\in\g[\mu]$, the current $a(m)$ has weight $\mu$ for every
$m\in\Z$, while its real degree is $m+\eta(\mu)$.
We now give a rank condition under which an induced module has a nonzero
proper graded submodule. We work with an arbitrary free abelian group $Q$
and take $Q=\Z\Phi$ in Section~\ref{sec:necessary}.

Let $\q=\bigoplus_{\mu\in Q}\q_\mu$ be a finite-dimensional nilpotent
$Q$-graded Lie superalgebra. Compatibility with the bracket and parity
means that for all $\mu,\nu\in Q$ we have
\[
 [\q_\mu,\q_\nu]\subseteq\q_{\mu+\nu},\qquad
 \q_\mu=(\q_\mu\cap\q_{\bar0})\oplus(\q_\mu\cap\q_{\bar1}).
\]
Let $\p=\bigoplus_{\mu\in Q}\p_\mu$ be a graded subsuperalgebra of $\q$
with $\p_0=\q_0$. Let $f$ be an even linear functional on $\q$ vanishing
on $[\p,\p]$ and on $\q_\mu$ for $\mu\ne0$.
Then $f|_{\p}$ is an even Lie superalgebra homomorphism to $\C_{\bar0}$. Set
\[
 B_f(a,b)=f([a,b]),\qquad
 W=U(\q)\otimes_{U(\p)}\C_{f|_{\p}}.
\]
Giving $1\otimes1$ degree zero yields $W=\bigoplus_{\nu\in Q}W_\nu$, where
\[
 W_\nu=\Span_\C\{x_1\cdots x_s(1\otimes1)\mid
 s\ge0,\ x_i\in\q_{\mu_i},\ \textstyle\sum_i\mu_i=\nu\}.
\]
Thus $\q_\mu W_\nu\subseteq W_{\mu+\nu}$. Since $\p_0=\q_0$, $B_f(\q_0,\q)=f([\q_0,\q_0])=0$.
Only opposite degrees pair, so $B_f$ has even rank.
We use ordinary dimensions and ranks.

In the proof of Proposition~\ref{prop:necessary}, $\q$ is a quotient
of $\mathfrak n$ and $\p$ is the image of $S\cap\mathfrak n$.
For $\bB=\C K\oplus\h(0)\oplus\mathfrak n$ we identify $W$ with
$U(\bB)u$ as an $\mathfrak n$-module. With the resulting
$\bB$-action on $W$, induction in stages gives
\[
 \Mhat(\varphi)\cong U(\ghat)\otimes_{U(\bB)}W.
\]
Since $K$ and $\h(0)$ act by scalars on each $W_\nu$, every $Q$-graded
$\q$-submodule is stable under $\bB$. By PBW, a nonzero proper
$Q$-graded submodule of $W$ induces one of $\Mhat(\varphi)$.
For polarizations of nilpotent Lie superalgebras, see
\cite[\S\S3--4]{Herscovich}.

\begin{lemma}\label{lem:nil}
If
\begin{equation}\label{eq:defect}
 \dim\q-\dim\p>\tfrac12\rk B_f ,
\end{equation}
then $W$ has a nonzero proper $Q$-graded submodule.
\end{lemma}
\begin{proof}
We induct on $\dim\q$. By \eqref{eq:defect}, $\q\ne0$.
Homogeneity refers to both $Q$ and parity.

If a homogeneous central element $z$ lies outside $\p$, the natural
epimorphism from $W$ onto the module induced from $\p+\C z$ via $f$
preserves both gradings. By PBW its target is nonzero and its kernel
contains the nonzero vector $(z-f(z))(1\otimes1)$.

Suppose now that the center lies in $\p$. If it contains a nonzero
homogeneous $z\in\ker f$, then $zW=0$ and $f$ descends to an even
functional on $\q/\C z$. Passing to $(\q/\C z,\p/\C z)$ leaves
$W$ and both sides of \eqref{eq:defect} unchanged, so induction applies.

Both the center and $\ker f$ are graded. We may therefore assume that
$f$ is injective on the center, which is nonzero by nilpotence.
Thus the center is $\C z$ with $f(z)=1$. Since $f$ is even and supported
in degree zero, $z\in\q_0\cap\q_{\bar0}$. It acts as the identity on $W$.

The quotient $\q/\C z$ is nonzero by \eqref{eq:defect} and nilpotent.
Choose a homogeneous $b\notin\C z$ whose image in this quotient is central.
Since $[\q,b]=\C z$, there is a homogeneous $a$ with $[a,b]=z$.
Then $|a|=|b|$ and $a,b$ have opposite degrees $-\mu,\mu$.
If $\mu=0$, then $a,b\in\q_0=\p_0$, contrary to $f([a,b])=1$.
Thus $\mu\ne0$. Since $Q$ is torsion-free, $[b,b]\in\q_{2\mu}\cap\C z=0$.

The centralizer $\cC=\{c\in\q\mid[c,b]=0\}$ is a graded ideal of codimension
one. Since $[\q_0,b]\subseteq\q_\mu\cap\C z=0$, we have $\cC_0=\q_0$.
Moreover, $\q=\cC\oplus\C a$ and
\begin{equation}\label{eq:rankdrop}
 \rk B_f|_{\cC\times\cC}=\rk B_f-2 .
\end{equation}
Indeed, $B_f(a,b)=1$ and $B_f(b,\cC)=0$. Subtracting multiples of
$b$ from basis elements of a complement of $\C b$ in $\cC$ makes them
orthogonal to $a$. The block on $\C a+\C b$ has rank two.

\Needspace{6\baselineskip}
We distinguish two cases according to whether $\p$ centralizes $b$.

\proofcase{1} Suppose that $\p\subseteq\cC$.
If $b\notin\p$, then $\p+\C b$ is a subsuperalgebra and $f$ vanishes
on its brackets. Enlarging $\p$ as above gives a proper nonzero kernel.
If $b\in\p$, \eqref{eq:rankdrop} gives
\[
 \dim\cC-\dim\p>\tfrac12\rk B_f|_{\cC\times\cC}.
\]
Apply induction to $(\cC,\p)$ and induce the resulting submodule
from $\cC$ to $\q$. By PBW this induction is exact and faithful and
preserves the $Q$-grading.

\proofcase{2} Suppose that $\p\not\subseteq\cC$.
We may take $a\in\p$ with $[a,b]=z$. Then $b\notin\p$ since
$f([a,b])=1$. Set
\[
 \mathfrak r=\p\cap\cC,\qquad \p'=\mathfrak r\oplus\C b .
\]
Since $\mu\ne0$, $\p'_0=\cC_0$. As $b$ is central in $\cC$, $f([\p',\p'])=0$.
Now $\dim\p'=\dim\p$, so \eqref{eq:rankdrop} gives \eqref{eq:defect} for $(\cC,\p')$.
The PBW theorem and $f(b)=0$ give isomorphisms of $\cC$-modules
\[
 \begin{aligned}
 W|_{\cC}&\cong U(\cC)\otimes_{U(\mathfrak r)}\C_{f|_{\mathfrak r}},\\
 W/bW&\cong U(\cC)\otimes_{U(\p')}\C_{f|_{\p'}} .
 \end{aligned}
\]
Indeed, $\q=\cC+\p$. Take a homogeneous complement of $\mathfrak r$ in
$\cC$ and order $b$ first.

By induction $W/bW$ has a nonzero proper graded $\cC$-submodule $A$.
Let $\pi\colon W\to W/bW$ be the canonical map and set
\[
 B=\{v\in W\mid\pi(a^jv)\in A\text{ for every }j\ge0\}.
\]
Each map $v\mapsto\pi(a^jv)$ is homogeneous for both gradings.
Thus $B$ is graded, and $aB\subseteq B$ by definition.
For a homogeneous $c\in\cC$, commuting $c$
to the left in $a^jc$ expresses this product as a sum of elements
$c_i a^i$ with $c_i\in\cC$, since $[a,\cC]\subseteq\cC$.
Hence $B$ is a $\q$-submodule contained in $\pi^{-1}(A)\ne W$.

To see that $B\ne0$, take $w\in W$ with $0\ne\pi(w)\in A$.
Suppose first that $a$ is even. Since $a\in\p$ and $f(a)=0$, the
action of $a$ on $W$ is locally nilpotent. Indeed, $\ad a$ is
nilpotent on $\q$ and locally nilpotent on $U(\q)$.
Using $ab-ba=1$ on $W$ we obtain
\[
 v=\sum_{j\ge0}\frac{(-1)^j}{j!}b^ja^jw,\qquad
 av=0,\qquad \pi(v)=\pi(w).
\]
The sum is finite, so $0\ne v\in B$.

For odd $a$, we have $ab+ba=1$ on $W$. Since
$[a^2,b]=[a,[a,b]]=[a,z]=0$, we have $a^2=\tfrac12[a,a]\in\cC$.
Let $v=w-baw$. Then $\pi(v)=\pi(w)\ne0$ and $av=ba^2w$.
It follows that $v\in B$, since
\[
 \pi(a^{2j}v)=(a^2)^j\pi(w)\in A,\qquad
 \pi(a^{2j+1}v)=0\qquad(j\ge0).\qedhere
\]
\end{proof}

\Needspace{12\baselineskip}
\section{Modules over \texorpdfstring{$\ghat$}{the affine Lie superalgebra}}\label{sec:hat}

In this section we determine when the $\ghat$-module $\Mhat(\varphi)$
is irreducible. We use the notation and grading of
Section~\ref{sec:grading}.

\subsection{Singular vectors}

Let $\{h_i\}_{i=1}^{\dim\h}$ be a basis of $\h$. We use the same order of
root vectors and Cartan elements as in \cite{DGWY}. For $\alpha$ even and $\beta$ odd in $\Phi^+$, the order is
\begin{equation}\label{eq:PBW}
 \begin{array}{ccccc}
 e_\alpha(m)& x_\beta(m)& h_i(m)& y_\beta(m)& f_\alpha(m)\\[2pt]
 m\le N_\alpha & m\le N_\beta & m<0 & m\le N_{-\beta} & m\le N_{-\alpha}.
 \end{array}
\end{equation}
Fix an order of the basis elements in each group and arrange the
indices of each basis element in increasing order. Let $\Gamma$ be the
set of finite ordered tuples $\gamma=(a_1(m_1),\ldots,a_s(m_s))$
from \eqref{eq:PBW}, with repetitions allowed only for even elements.
For $\gamma\in\Gamma$, set
\[
 X(\gamma)=a_1(m_1)\cdots a_s(m_s),\qquad X(\mathbf0)=1,
\]
where $\mathbf0$ denotes the empty tuple. By the super-PBW theorem,
$\{X(\gamma)u\mid\gamma\in\Gamma\}$ is a basis of $\Mhat(\varphi)$.

\begin{definition}
A nonzero $\h(0)$-weight vector $w\in\Mhat(\varphi)$ is called
\textbf{singular} if for all $i\ge1$,
\begin{equation}\label{eq:sing}
 \begin{aligned}
 e_\alpha(N_\alpha+i)w&=f_\alpha(N_{-\alpha}+i)w=0
      &&(\alpha\in\Phi^+,\ |\alpha|=\bar0),\\
 x_\beta(N_\beta+i)w&=y_\beta(N_{-\beta}+i)w=0
      &&(\beta\in\Phi^+,\ |\beta|=\bar1),\\
 (h(i)-\varphi(h(i)))w&=0 &&(h\in\h).
 \end{aligned}
\end{equation}
\end{definition}

For $\gamma\in\Gamma$ define its \textbf{length} and
\textbf{true height} by
\[
 \ell(\gamma)=s,\qquad
 \Ht(\gamma)=N\ell(\gamma)-\sum_{i=1}^s\deg a_i(m_i).
\]
We use the same formula for a product of homogeneous currents before
reordering, with $K$ acting as $\kappa$. The grading \eqref{eq:deg}
allows $N_\alpha<-1$.

For any nonzero $w=\sum_{\gamma\in\Gamma}c_\gamma X(\gamma)u$ set
\[
 \Ht(w)=\max\{\Ht(\gamma)\mid c_\gamma\ne0\}.
\]
By \eqref{eq:positive}, the true heights of the elements in
\eqref{eq:PBW} are positive and bounded away from zero. Only finitely
many such elements, and hence only finitely many tuples in $\Gamma$,
have true height below a given bound.

\begin{lemma}\label{lem:sing}
Every nonzero submodule of $\Mhat(\varphi)$ contains a singular vector.
\end{lemma}
\begin{proof}
Choose a basis of $S\cap\mathfrak n$ consisting of currents $a(m)$
with $a\in\h$ or $a\in\g[\alpha]$ for some $\alpha\in\Phi$.
For each such current we have
\[
 (a(m)-\varphi(a(m)))X(\gamma)u=[a(m),X(\gamma)]u.
\]
Indeed, $\varphi(a(m))=0$ for odd $a$. Since the degrees add under
brackets, a noncentral term on the right has true height
$\Ht(\gamma)-\deg a(m)$. A central term has one fewer factor and
hence true height $\Ht(\gamma)-\deg a(m)-N$.

In reordering a product, a bracket lowers the true height by $N$,
or by $2N$ for a central term. An odd square is half its bracket.
Replacing $h(j)u$ by $\varphi(h(j))u$ for $j\ge0$ lowers the true
height by $N-j\ge0$ if the scalar is nonzero, by \eqref{eq:tail}.
It follows that
\[
 \Ht\bigl((a(m)-\varphi(a(m)))w\bigr)
 \le\Ht(w)-\deg a(m)<\Ht(w)
\]
provided the vector on the left is nonzero.

Since the PBW basis consists of $\h(0)$-weight vectors, each submodule
is the direct sum of its weight spaces. In a nonzero submodule choose
a nonzero weight vector $w$ of least true height.
Since $(a(m)-\varphi(a(m)))w$ is either zero or a weight vector,
the above inequality implies \eqref{eq:sing}.
\end{proof}

\begingroup
\setlength{\abovedisplayskip}{12pt plus 2pt minus 2pt}
\setlength{\belowdisplayskip}{\abovedisplayskip}
\setlength{\parskip}{4pt plus .7pt minus .5pt}
\subsection{Necessary conditions for irreducibility}\label{sec:necessary}

We first show that $\Mhat(\varphi)$ is reducible whenever
$\varphi(h_\alpha(N(\alpha)))=0$ for some $\alpha\in\Delta$.
Take $Q=\Z\Phi$ in Lemma~\ref{lem:nil}. It is free abelian since
it is a finitely generated subgroup of $\widetilde{\h}^{*}$.
For $0\ne a\in\g[\mu]$, $a(m)$ has $Q$-degree $\mu$ and real degree
$m+\eta(\mu)$. Thus
\[
 \mathfrak n=\bigoplus_{\mu\in Q}\mathfrak n_\mu,\qquad
 \mathfrak n_\mu=\bigoplus_{m+\eta(\mu)>0}\g[\mu](m).
\]
Let $\mathfrak n_{>N}$ be the sum of the spaces of real degree greater
than $N$. This graded ideal of $\mathfrak n$ lies in $S\cap\ker\varphi$
by \eqref{eq:positive} and \eqref{eq:tail}. Set
\[
 \q=\mathfrak n/\mathfrak n_{>N},\qquad
 \p=(S\cap\mathfrak n)/\mathfrak n_{>N}.
\]
Only finitely many real degrees occur in $(0,N]$, each with a
finite-dimensional component. Since brackets add degrees, $\q$ is
nilpotent. The induced $Q$-gradings have components
\[
 \begin{aligned}
 \q_0=\p_0&=\bigoplus_{j=1}^N\h(j),\\
 \q_\alpha&=\bigoplus_{0<m+\eta(\alpha)\le N}\g[\alpha](m),\\
 \p_\alpha&=\bigoplus_{N_\alpha<m\le N-\eta(\alpha)}\g[\alpha](m)
 \end{aligned}
\]
for $\alpha\in\Phi$, where we identify currents with their images.
All other components vanish. Define $f$ by $f|_{\q_0}=\varphi|_{\q_0}$
and $f(\q_\alpha)=0$ for $\alpha\in\Phi$. Since $\q_0$ is purely even,
$f$ is even. Its restriction to $\p$ is induced by $\varphi|_{S\cap\mathfrak n}$.

\begin{lemma}\label{lem:rank}
We have
\[
 \tfrac12\rk B_f\le\dim\q-\dim\p=\sum_{\alpha\in\Phi^+}N(\alpha).
\]
The equality $\tfrac12\rk B_f=\dim\q-\dim\p$ holds if and only if
$\varphi(h_\alpha(N(\alpha)))\ne0$ for all $\alpha\in\Delta$.
\end{lemma}
\begin{proof}
Fix $\alpha\in\Phi^+$. For even $\alpha$ let $a=e_\alpha$ and
$b=f_\alpha$. For odd $\alpha$ let $a=x_\alpha$ and $b=y_\alpha$.
Let $s$ be the unique integer such that $0<s+\eta(\alpha)<1$.

Since $0<1-s+\eta(-\alpha)<1$, the elements
\[
 a(s+i),\quad b(1-s+i)\qquad(0\le i<N)
\]
give bases of $\q_\alpha$ and $\q_{-\alpha}$, respectively.
By Lemma~\ref{lem:grading}, $s\le N_\alpha+1$ and
$1-s\le N_{-\alpha}+1$. By \eqref{eq:positive}, the elements $a(m)$ with $s\le m\le N_\alpha$
and $b(m)$ with $1-s\le m\le N_{-\alpha}$ have degree less
than $N$, so they occur in these bases. The remaining basis elements lie in $\p$. The number of basis elements modulo $\p$ is
\[
 (N_\alpha-s+1)+(N_{-\alpha}+s)=N(\alpha).
\]

\Needspace{9\baselineskip}
Since $[a,b]=h_\alpha$, the matrix of $B_f$ on
$\q_\alpha\times\q_{-\alpha}$ is
\[
 \bigl(\varphi(h_\alpha(1+i+j))\bigr)_{0\le i,j<N}.
\]
By \eqref{eq:tail} the entries with $1+i+j>N(\alpha)$ are zero.
The first $N(\alpha)$ rows and columns form an antitriangular block
with $\varphi(h_\alpha(N(\alpha)))$ on the antidiagonal.
Thus the rank is at most $N(\alpha)$, with equality if and only if
this scalar is nonzero. The reverse pairing has the same rank.
Since $B_f$ pairs only opposite nonzero degrees, summing over
$\Phi^+$ proves the assertion.
\end{proof}

\begin{proposition}\label{prop:necessary}
If $\varphi(h_\alpha(N(\alpha)))=0$ for some $\alpha\in\Delta$, then
$\Mhat(\varphi)$ is reducible at \mbox{every level}.
\end{proposition}
\begin{proof}
By Lemma~\ref{lem:rank}, $\tfrac12\rk B_f<\dim\q-\dim\p$.
Thus Lemma~\ref{lem:nil} gives a nonzero proper
$Q$-graded submodule $A$ of
\[
 W=U(\q)\otimes_{U(\p)}\C_{f|_\p}.
\]

Let $\bB=\C K\oplus\h(0)\oplus\mathfrak n$. Then $S\subseteq\bB$
by Lemma~\ref{lem:grading}. The ideal $\mathfrak n_{>N}$ of $\bB$
annihilates $u$, hence also $U(\bB)u$. Via $\mathfrak n\to\q$, the
super-PBW theorem identifies $W$ with $U(\bB)u$ as an
$\mathfrak n$-module, with $1\otimes1$ corresponding to $u$.
On $W_\nu$, $h(0)$ acts as
$\varphi(h(0))+\nu(h)$. Thus $A$ is stable under $\h(0)$ and $K$.
Under the natural isomorphism
\[
 U(\ghat)\otimes_{U(\bB)} W\longrightarrow\Mhat(\varphi),
 \qquad X\otimes w\longmapsto Xw ,
\]
$U(\ghat)\otimes_{U(\bB)} A$ is a nonzero proper submodule by PBW.
\end{proof}

We next use the quadratic Sugawara operator $T(-2)$ to prove
reducibility at the \mbox{critical level}.

\begin{proposition}\label{prop:critical}
If $\kappa=-h^\vee$, then $\Mhat(\varphi)$ is reducible.
\end{proposition}
\begin{proof}
By \eqref{eq:sug}, $T(-2)$ is an even endomorphism of $\Mhat(\varphi)$.
Filter $\Mhat(\varphi)$ by PBW length. By the super-PBW theorem, its
associated graded space identifies with the supersymmetric algebra $A$
on the span of the currents in \eqref{eq:PBW}. Let $P\in A$ be the
symbol of $T(-2)u$ in length two. Setting the root variables equal
to zero in $P$ gives
\[
 \sum_{i=1}^{\dim\h} h_i(-1)h^i(-1),
\]
where $\{h^i\}$ is dual to $\{h_i\}$. Indeed, the two Cartan indices
must be negative and have sum $-2$. The displayed polynomial is nonzero
by nondegeneracy of the form on $\h$.

In particular the component of $P$ of exterior degree zero is a
nonzero polynomial in the even variables. Thus multiplication by $P$
is injective, as is seen by considering terms of least exterior degree
in any nonzero multiplier. Since
$T(-2)X(\gamma)u=X(\gamma)T(-2)u$, the action of $T(-2)$ on the
associated graded space is multiplication by $P$. Hence $T(-2)$
increases the largest PBW length of every nonzero vector by two.
Consequently $T(-2)\Mhat(\varphi)$ is a nonzero submodule which
does not contain $u$.
\end{proof}

\endgroup
\Needspace{12\baselineskip}
\subsection{Sufficiency and the irreducibility criterion}\label{sec:sufficient}

To prove sufficiency in Theorem~\ref{thm:A}, we first assume only that
\begin{equation}\label{eq:regular}
 \varphi(h_\alpha(N(\alpha)))\ne0\qquad(\alpha\in\Delta).
\end{equation}
The assumption $\kappa\ne-h^\vee$ will be used only in
Lemma~\ref{lem:unique}.

Let $\alpha,\beta,\alpha+\beta\in\Phi$. Since
$h_{\alpha+\beta}=h_\alpha+h_\beta$, it follows from
\eqref{eq:tail} and \eqref{eq:regular} that
\begin{equation}\label{eq:max}
 N(\alpha+\beta)\le\max\{N(\alpha),N(\beta)\}.
\end{equation}
Indeed, a larger value would force both summands to vanish under
$\varphi$ at the index $N(\alpha+\beta)$.

In Lemma~\ref{lem:sing} we used the true height to find a singular
vector in a submodule. To determine the terms of a fixed singular
vector we take into account the individual integers $N(\alpha)$.
For $h\in\h$, write
\[
 \widetilde h(j)=
 \begin{cases}
 h(j),&j<0,\\
 h(j)-\varphi(h(j)),&j\ge0 .
 \end{cases}
\]
For $a\in\g[\alpha]$ with $\alpha\in\Phi$, set
\begin{equation}\label{eq:w}
 \rho(a(m))=\tfrac12 N(\alpha)-m,\qquad
 \rho(\widetilde h(j))=-j,\qquad \rho(1)=0.
\end{equation}
For a product of these operators, $\rho$ is the sum of the values of
its factors before any commutation relations are applied. Write $\rho(\gamma)=\rho(X(\gamma))$ and let $\ell_\h(\gamma)$
denote the number of Cartan elements in $X(\gamma)$.
The values of $\rho$ may be negative, but each vector has a finite
PBW expansion.

\begin{lemma}\label{lem:compare}
Let $X$ be a product of the operators in \eqref{eq:w}. If
$X(\gamma)u$ occurs with nonzero coefficient in $Xu$, then
$\rho(\gamma)\le\rho(X)$. In case of equality, the number of Cartan
elements cannot increase. Apart from interchanges of adjacent
elements, only the following operations preserve $\rho$.
\begin{enumerate}[label=(\arabic*),leftmargin=2em,itemsep=4pt,topsep=5pt]
\item Take the bracket of a Cartan element with a root vector, or
the central term in the bracket of two Cartan elements.
\item For $a\in\g[\alpha]$, $b\in\g[-\alpha]$ and $m+n=N(\alpha)$,
take the scalar term $(a,b)\varphi(h_\alpha(N(\alpha)))$ in
$[a(m),b(n)]$.
\end{enumerate}
\end{lemma}
\begin{proof}
The assertions involving Cartan elements follow from \eqref{eq:aff}.
We compare weights in $\Phi$ before restriction to $\h$.
For $\alpha,\beta\in\Phi$ with $\beta\ne-\alpha$, a nonzero bracket lowers $\rho$ by
\[
 \tfrac12\bigl(N(\alpha)+N(\beta)-N(\alpha+\beta)\bigr)
 \ge\tfrac12\min\{N(\alpha),N(\beta)\}>0
\]
by \eqref{eq:max}. This also applies to the square of an odd root
vector if it is nonzero.

For opposite weights, let $a\in\g[\alpha]$, $b\in\g[-\alpha]$ and
$s=m+n$. Then
\[
 \begin{aligned}
 \rho(a(m)b(n))&=N(\alpha)-s,\\
 [a(m),b(n)]&=(a,b)\bigl(h_\alpha(s)+m\delta_{s,0}K\bigr).
 \end{aligned}
\]
The term $\widetilde h_\alpha(s)$ has value $-s$. The central term
requires $s=0$ and also lowers $\rho$. By \eqref{eq:tail}, a nonzero
scalar from $h_\alpha(s)$ requires $0\le s\le N(\alpha)$. It preserves
$\rho$ precisely for $s=N(\alpha)$.

Finally, $\widetilde h(j)u=0$ for $j\ge0$ and $a(m)u=0$ for
$m>N_\alpha$. This proves the lemma.
\end{proof}

\begingroup
\setlength{\abovedisplayskip}{12pt plus 2pt minus 2pt}
\setlength{\belowdisplayskip}{\abovedisplayskip}
\setlength{\parskip}{4pt plus .7pt minus .5pt}
\Needspace{10\baselineskip}
Let $w=\sum_{\gamma\in\Gamma}c_\gamma X(\gamma)u$ be a singular vector.
Set
\[
 \begin{aligned}
 H&=\max\{\rho(\gamma)\mid c_\gamma\ne0\},\\
 l&=\max\{\ell_\h(\gamma)\mid c_\gamma\ne0,\ \rho(\gamma)=H\}.
 \end{aligned}
\]
Among the terms of value $H$ we first consider those with $l$ Cartan
elements.

\begin{lemma}\label{lem:leading}
If $c_\gamma\ne0$, $\rho(\gamma)=H$ and $\ell_\h(\gamma)=l$, then
$X(\gamma)$ consists entirely of \mbox{Cartan elements}.
\end{lemma}
\begin{proof}
Suppose that $a(m)$ occurs in $X(\gamma)$ for some $a\in\g[\beta]$,
$\beta\in\Phi$. Delete one occurrence of $a(m)$ from $\gamma$ and
denote the resulting tuple by $\gamma'$. Choose $b\in\g[-\beta]$
with $(b,a)=1$. Since $m\le N_\beta$, we have
\[
 n=N(\beta)-m>N_{-\beta},\qquad b(n)w=0.
\]
Consider the coefficient of $X(\gamma')u$ in $b(n)w$. We have
\[
 \rho(\gamma')=H+\rho(b(n)),\qquad \ell_\h(\gamma')=l .
\]
By Lemma~\ref{lem:compare}, a term $c_\tau X(\tau)u$ can occur in
this calculation only if $\rho(\tau)=H$ and $\ell_\h(\tau)=l$.
In particular, no bracket with a Cartan element is possible.

Two root vectors of weights $\alpha$ and $-\alpha$ in $X(\tau)$ have
index sum at most $N_\alpha+N_{-\alpha}=N(\alpha)-1$.
Thus part~(2) of Lemma~\ref{lem:compare} can apply only
to $b(n)$ and a root vector of weight $\beta$ in $X(\tau)$ with index
$N(\beta)-n=m$. Since $\g[\beta]$ is one-dimensional, this root vector is $a(m)$.
Removing it must leave $\gamma'$, so
$\tau=\gamma$. The coefficient is therefore
\[
 \pm k c_\gamma\,\varphi(h_\beta(N(\beta))),
\]
where $k$ is the multiplicity of $a(m)$ in $X(\gamma)$.
For odd $a$ we have $k=1$. For even $a$ all $k$ terms have the same
sign. This contradicts \eqref{eq:regular}.
\end{proof}

Suppose that $w\notin\C u$. If $c_{\mathbf0}\ne0$, then $w$ and $u$
have the same $\h(0)$-weight. Replacing $w$ by the singular vector
$w-c_{\mathbf0}u$ and choosing $H,l$ again, we may assume
$c_{\mathbf0}=0$. By Lemma~\ref{lem:leading},
\[
 P=\sum_{\substack{\rho(\gamma)=H\\\ell_\h(\gamma)=l}}
      c_\gamma X(\gamma)
\]
is a nonconstant polynomial in the commuting variables $h_i(-j)$,
where $1\le i\le\dim\h$ and $j\ge1$. In particular, $l\ge1$.

\medskip
To compute the action of the positive Cartan currents on $w$, we
first relate the terms of value $H$ with $l-1$ Cartan factors to $P$.
Fix $n\ge1$ such that $h_i(-n)$ occurs in $P$ for some $i$.
For $h\in\h$, let $\partial_h$ be the derivation of the Cartan
polynomial algebra determined by
\[
 \partial_h h'(-j)=\delta_{n,j}(h,h')\qquad(h'\in\h,\ j\ge1).
\]
Thus $\partial_{h_\alpha}h'(-n)=\alpha(h')$. Each monomial of
$\partial_h P$ has value $H-n$ and length $l-1$.

\endgroup
\Needspace{27\baselineskip}
For $\alpha\in\Phi^+$, let
\[
 N_\alpha+1-n\le s\le N_\alpha,\qquad t=N(\alpha)-n-s .
\]
Then $t\le N_{-\alpha}$. In the PBW expansion of
$w$, collect the terms of value $H$ with $l-1$ Cartan elements and
exactly two root vectors of weights $\alpha,-\alpha$ and indices
$s,t$, respectively. Write their sum as
\[
 \begin{cases}
 e_\alpha(s)P_{\alpha,s}f_\alpha(t)u,&|\alpha|=\bar0,\\
 x_\alpha(s)P_{\alpha,s}y_\alpha(t)u,&|\alpha|=\bar1 .
 \end{cases}
\]
Here $P_{\alpha,s}$ is a Cartan polynomial, taken to be zero if no
such terms occur.

\begin{lemma}\label{lem:coeff}
For $\alpha\in\Phi^+$ and $N_\alpha+1-n\le s\le N_\alpha$, we have
\begin{equation}\label{eq:coef}
 \varphi(h_\alpha(N(\alpha)))P_{\alpha,s}
      =(-1)^{|\alpha|}\partial_{h_\alpha}P .
\end{equation}
\end{lemma}
\begin{proof}
Let $m=N(\alpha)-s$. Then $m>N_{-\alpha}$ and $m-n=t$.
For even $\alpha$ let $a=e_\alpha$ and $b=f_\alpha$.
For odd $\alpha$ let $a=x_\alpha$ and $b=y_\alpha$.
By \eqref{eq:sing}, $b(m)w=0$.

We compare the coefficients of the PBW vectors $Zb(t)u$, where
$Z$ runs over the Cartan monomials of length $l-1$ and value $H-n$.
Since
\[
 \rho(Zb(t))=H-n+\rho(b(t))=H+\rho(b(m)),
\]
Lemma~\ref{lem:compare} shows that a term of $w$ can contribute only
if it has value $H$ and at least $l-1$ Cartan factors.
By the choice of $l$, there are two cases.

\proofcase{1} The original term has $l$ Cartan factors.
By Lemma~\ref{lem:leading}, it is a term of $Pu$.
Exactly one Cartan factor must be removed. Since $m-t=n$, the
required bracket is
\[
 [b(m),h_i(-n)]=\alpha(h_i)b(t).
\]
Summing over all occurrences of $h_i(-n)$ and all $i$ gives
$(\partial_{h_\alpha}P)b(t)u$.

\proofcase{2} The original term has $l-1$ Cartan factors.
No Cartan factor can be removed. Two root vectors of weights $\beta$ and
$-\beta$ in the original PBW monomial have index sum at most $N(\beta)-1$. Thus, by Lemma~\ref{lem:compare}, a
scalar contribution must involve $b(m)$.

Since $b(m)u=0$, we must pair $b(m)$ with $a(s)$, where
$m+s=N(\alpha)$. No second pair can be removed. To leave $Zb(t)u$,
the original monomial must therefore be $a(s)Zb(t)$ by the PBW order.

As $a(s)$ is the leftmost factor, no interchange is needed.
Since $m+s=N(\alpha)>0$, there is no central term and
\[
 [b(m),a(s)]=-(-1)^{|\alpha|}h_\alpha(N(\alpha)).
\]
Only the scalar part of $h_\alpha(N(\alpha))$ contributes, since
the term involving $\widetilde h_\alpha(N(\alpha))$ lowers $\rho$.

Combining the two cases gives
\[
 \bigl(\partial_{h_\alpha}P
  -(-1)^{|\alpha|}\varphi(h_\alpha(N(\alpha)))P_{\alpha,s}\bigr)b(t)u=0 .
\]
The linear independence of the vectors $Zb(t)u$ gives \eqref{eq:coef}.
\end{proof}

\Needspace{34\baselineskip}
\begin{proposition}\label{prop:identity}
Let $w$, $P$ and $n$ be as above. For $h\in\h$, the sum of the pure Cartan terms of value $H-n$ and
length $l-1$ in $(h(n)-\varphi(h(n)))w$ is
\begin{equation}\label{eq:identity}
 n(\kappa+h^\vee)(\partial_h P)u .
\end{equation}
\end{proposition}
\begin{proof}
Since $h(n)u=\varphi(h(n))u$, we have
\[
 (h(n)-\varphi(h(n)))w
   =\sum_{\gamma\in\Gamma}c_\gamma[h(n),X(\gamma)]u .
\]
Since $\rho(\widetilde h(n))=-n$, Lemma~\ref{lem:compare} shows
that only terms of value $H$ in $w$ can contribute. We consider
separately the brackets with Cartan elements and with root vectors.

\proofcase{1} The bracket is taken with a Cartan element.
The original term must have $l$ Cartan factors, so it belongs to
$Pu$ by Lemma~\ref{lem:leading}. Since
\[
 [h(n),h_i(-j)]=n\delta_{n,j}(h,h_i)K,
\]
the contribution is $n\kappa(\partial_h P)u$.

\proofcase{2} The bracket is taken with a root vector.
This raises its index by $n$. By Lemmas~\ref{lem:compare}
and~\ref{lem:leading}, the original term has exactly $l-1$ Cartan
factors, none of which can be removed.

Two unshifted root vectors of weights $\alpha$ and $-\alpha$ have
index sum at most $N(\alpha)-1$. Hence every
scalar bracket preserving $\rho$ must involve the shifted root
vector. Once this bracket is taken, no other root vector can be
removed. To obtain a pure Cartan term, the original monomial must
therefore have exactly two root vectors.

Write it as $a(s)Zb(t)$, with $a,b$ as in Lemma~\ref{lem:coeff}.
We have
\[
 \begin{aligned}
 [h(n),a(s)Zb(t)]
  &=\alpha(h)a(s+n)Zb(t)+a(s)[h(n),Z]b(t)\\
  &\quad-\alpha(h)a(s)Zb(t+n).
 \end{aligned}
\]
The middle term has too few Cartan factors. The last term either
annihilates $u$ or is already in PBW order. The same holds for the
first term if $s+n\le N_\alpha$.

Thus we need $s+n>N_\alpha$. We move $a(s+n)$ past $Z$ without
taking any brackets. By Lemma~\ref{lem:compare}, the scalar term
in $[a(s+n),b(t)]$ can contribute only if $s+n+t=N(\alpha)$. Hence
\[
 N_\alpha+1-n\le s\le N_\alpha,\qquad
 t=N(\alpha)-n-s\le N_{-\alpha}.
\]
For both even and odd $\alpha$, the normalization in
Section~\ref{sec:grading} and $s+n+t=N(\alpha)>0$ give
\[
 [a(s+n),b(t)]=h_\alpha(N(\alpha)).
\]
There are exactly $n$ choices of $s$. By \eqref{eq:coef}, the
contribution for each $\alpha\in\Phi^+$ is
\[
 \sum_{s=N_\alpha+1-n}^{N_\alpha}
 \alpha(h)\varphi(h_\alpha(N(\alpha)))P_{\alpha,s}u
 =n(-1)^{|\alpha|}\alpha(h)(\partial_{h_\alpha}P)u .
\]

By \eqref{eq:trace} and the nondegeneracy of the form on $\h$,
\[
 \sum_{\alpha\in\Phi^+}(-1)^{|\alpha|}\alpha(h)h_\alpha=h^\vee h .
\]
Since $\partial_h$ is linear in $h$, the second case contributes
$nh^\vee(\partial_h P)u$. Adding the first contribution gives
\eqref{eq:identity}.
\end{proof}

\Needspace{11\baselineskip}
We can now determine all singular vectors at a noncritical level.

\begin{lemma}\label{lem:unique}
Suppose that $\varphi(h_\alpha(N(\alpha)))\ne0$ for all $\alpha\in\Delta$
and $\varphi(K)\ne-h^\vee$. Then every singular vector in $\Mhat(\varphi)$
is a nonzero scalar multiple of $u$.
\end{lemma}
\begin{proof}
Suppose that $w\notin\C u$ is singular. Subtracting its constant
term if necessary, we may assume $c_{\mathbf0}=0$. Choose $P$ and $n$
as above.
By \eqref{eq:sing} and \eqref{eq:identity},
\[
 0=n(\kappa+h^\vee)(\partial_h P)u\qquad(h\in\h).
\]
Since $n\ge1$ and $\kappa\ne-h^\vee$, the linear independence of the
Cartan monomials applied to $u$ gives $\partial_h P=0$ for all $h\in\h$.
The form on $\h$ is nondegenerate, so all partial derivatives of $P$
with respect to the variables $h_i(-n)$ vanish. This contradicts
the choice of $n$.
\end{proof}

\Needspace{12\baselineskip}
We can now complete the proof of Theorem~\ref{thm:A}.

\begin{theorem}\label{thm:main}
Let $S$ be the Lie subsuperalgebra in \eqref{eq:S} and suppose that
$N(\alpha)=N_\alpha+N_{-\alpha}+1\ge1$ for all $\alpha\in\Delta$.
Let $\varphi\colon S\to\C_{\bar0}$ be an even Lie superalgebra
homomorphism. Then the $\ghat$-module $\Mhat(\varphi)$ is irreducible
if and only if
\[
 \varphi\bigl(h_\alpha(N(\alpha))\bigr)\ne0
 \quad\text{for all }\alpha\in\Delta
 \qquad\text{and}\qquad \varphi(K)\ne-h^\vee .
\]
\end{theorem}
\begin{proof}
Necessity follows from Propositions~\ref{prop:necessary} and~\ref{prop:critical}.
For sufficiency, let $W$ be a nonzero submodule of $\Mhat(\varphi)$.
By Lemmas~\ref{lem:sing} and~\ref{lem:unique}, $W$ contains $u$.
Thus $W=\Mhat(\varphi)$.
\end{proof}

As an application, we obtain the following irreducibility criterion
for the Takiff modules in Section~\ref{subsec:takiff}.

\begin{corollary}\label{cor:takiff}
Let $S$ be as in Theorem~\ref{thm:main}, and suppose that $N_\alpha\ge-1$
for every $\alpha\in\Delta$. Set $N=\max_{\alpha\in\Delta}N(\alpha)$,
and let $\psi\colon\p_N\to\C_{\bar0}$ be an even Lie superalgebra
homomorphism, where $\p_N$ is the image of $S\cap\g[t]$ in $T_N(\g)$. Then the $T_N(\g)$-module
$W_N(\psi)$ is irreducible if and only if
\[
 \psi\bigl(h_\alpha(N(\alpha))\bigr)\ne0
 \qquad\text{for all }\alpha\in\Delta .
\]
\end{corollary}
\begin{proof}
Lift $\psi$ to $S\cap\g[t]$. Since $N_\alpha\ge-1$ for all $\alpha$,
we have $S=(S\cap\g[t])\oplus\C K$, and no central term occurs in a bracket
of two elements of $S\cap\g[t]$. Hence setting $\varphi(K)=\kappa$ with
$\kappa\ne-h^\vee$ extends the lift to an even Lie superalgebra homomorphism
$\varphi\colon S\to\C_{\bar0}$, and $\varphi$ induces $\psi$ as in
Section~\ref{subsec:takiff}.

Suppose that $\psi(h_\alpha(N(\alpha)))=0$ for some $\alpha$.
Since $N_\beta\ge-1$ for every $\beta\in\Phi$, multiplying $\eta$ by
a sufficiently small positive scalar preserves the inequalities
$N_\beta+1+\eta(\beta)>0$ and gives $0<|\eta(\beta)|<1$. Then $\mathfrak n\subseteq\g[t]$
and $\bB\subseteq\ghat_{\ge0}$. By the proof of
Proposition~\ref{prop:necessary}, $U(\bB)u$ has a nonzero proper
$\bB$-submodule $A$. By Section~\ref{subsec:takiff} and the super-PBW theorem,
\[
 U(\ghat_{\ge0})\otimes_{U(\bB)}A
 \ \subsetneq\ U(\ghat_{\ge0})\otimes_{U(\bB)}U(\bB)u
 \ \cong\ W_N(\psi).
\]
The submodule on the left is nonzero.

Conversely, suppose that $\psi(h_\alpha(N(\alpha)))\ne0$ for every
$\alpha\in\Delta$. By \eqref{eq:takiff} and Theorem~\ref{thm:main},
the induced $\ghat$-module is irreducible. Since $U(\ghat)$ is free
as a right $U(\ghat_{\ge0})$-module, $W_N(\psi)$ is irreducible.
\end{proof}

\Needspace{6\baselineskip}
For an ordinary simple Lie algebra, taking $N_\alpha=-1$ and
$N_{-\alpha}=N$ for every positive root gives the Verma modules
in \cite{Wilson}. For related constructions see \cite{FR,CFRW}.
In particular, \cite[Theorem~15.2.10]{CFRW} gives a simplicity criterion
for finite generalised singularity modules defined by parabolic
filtrations of reductive Lie algebras. For a simplicity criterion for Kac
modules over Takiff superalgebras of type~I, see
\cite[Proposition~19]{CW}.

\Needspace{12\baselineskip}
\subsection{Existence of irreducible modules}

Theorem~\ref{thm:main} gives a condition on the integers $N_\alpha$
alone for the existence of an irreducible module at a prescribed
noncritical level.

\begin{corollary}\label{cor:exist}
Fix $S$ as in Theorem~\ref{thm:main} and $\kappa\ne-h^\vee$. There
exists an even Lie superalgebra homomorphism $\varphi\colon S\to\C_{\bar0}$
with $\varphi(K)=\kappa$ for which $\Mhat(\varphi)$ is irreducible if and only if
\begin{equation}\label{eq:exist}
 h_\alpha\notin
 \Span_\C\{h_\beta\mid\beta\in\Delta,\ N(\beta)<N(\alpha)\}
 \qquad(\alpha\in\Delta).
\end{equation}
\end{corollary}
\begin{proof}
For $1\le j\le N$ set
$V_j=\Span_\C\{h_\beta\mid N(\beta)<j\}$. By
\eqref{eq:tail}, the linear functional
$h\mapsto\varphi(h(j))$ vanishes on $V_j$. The necessity of
\eqref{eq:exist} follows from Theorem~\ref{thm:main}.

Conversely, suppose that \eqref{eq:exist} holds. For each $j$ the
images of the $h_\alpha$ with $N(\alpha)=j$ in $\h/V_j$ are nonzero.
Choose a linear functional on $\h/V_j$ which is nonzero on each of
these images. This is possible since a complex vector space cannot
be the union of finitely many proper hyperplanes. Composing with
$\h\to\h/V_j$ defines $\varphi$ on $\h(j)$. Take $\varphi(K)=\kappa$,
choose $\varphi$ arbitrarily on $\h(0)$ and set it equal to zero on the
remaining Cartan components and on the root vectors of $S$.
Then $\varphi$ satisfies \eqref{eq:tail} and hence is an even Lie
superalgebra homomorphism. By Theorem~\ref{thm:main},
$\Mhat(\varphi)$ is irreducible.
\end{proof}

In particular, if $\alpha,2\alpha\in\Delta$, then $h_{2\alpha}=2h_\alpha$
and irreducibility forces $N(\alpha)=N(2\alpha)$. More generally, if
$\Mhat(\varphi)$ is irreducible, the number of distinct integers $N(\alpha)$
is at most $\dim\h$. Indeed, choosing one root for each of the distinct
values in increasing order gives linearly independent Cartan elements
by \eqref{eq:exist}.

Condition \eqref{eq:exist} can be stated in terms of subspaces of $\h^*$.
For an integer $k\ge0$ set
\[
 \Delta_{\le k}=\{\alpha\in\Delta\mid N(\alpha)\le k\}.
\]

\begin{proposition}\label{prop:subspaces}
Condition \eqref{eq:exist} holds if and only if for every integer $k\ge0$
there is a linear subspace $U_k\subseteq\h^*$ such that
$\Delta_{\le k}=\Delta\cap U_k$.
\end{proposition}
\begin{proof}
The form on $\h$ identifies $h_\alpha$ with $\alpha$.
Suppose that \eqref{eq:exist} holds and set $U_k=\Span_\C\Delta_{\le k}$.
A root $\alpha\in\Delta\cap U_k$ with $N(\alpha)>k$ would contradict
\eqref{eq:exist}. Hence $\Delta\cap U_k=\Delta_{\le k}$.

Conversely, suppose that the subspaces $U_k$ exist and that \eqref{eq:exist}
fails for some $\alpha$. For $k=N(\alpha)-1$ this gives
$\alpha\in\Span_\C\Delta_{\le k}\subseteq U_k$. Thus
$\alpha\in\Delta\cap U_k=\Delta_{\le k}$ and $N(\alpha)\le k$, a contradiction.
\end{proof}

For a linear subspace $U\subseteq\h^*$, the set $\Delta\cap U$ consists of the
roots which vanish on a generic element of the annihilator of $U$ in $\h$.
If $\g$ is a simple Lie algebra, these sets are the root systems of the Levi
subalgebras containing $\h$. In this case \eqref{eq:exist} says that the sets
$\Delta_{\le k}$ form a Levi filtration of $\Delta$ in the sense of
\cite[Definition~3.1.2]{CFRW}.

\Needspace{18\baselineskip}
Every function $\Delta\to\Z_{>0}$ satisfying the condition in
Proposition~\ref{prop:subspaces} arises from a suitable choice of the integers $N_\alpha$.

\begin{proposition}\label{prop:realise}
Let $\sigma\colon\Delta\to\Z_{>0}$ be a function such that for every integer $k\ge0$
the set $\{\alpha\in\Delta\mid\sigma(\alpha)\le k\}$ has the form $\Delta\cap U_k$
for a linear subspace $U_k\subseteq\h^*$. Then there are integers $N_\alpha$
satisfying \eqref{eq:closed} such that $N(\alpha)=\sigma(\alpha)$ for all
$\alpha\in\Delta$. In particular, for these integers and every $\kappa\ne-h^\vee$
there is an irreducible module $\Mhat(\varphi)$ of level $\kappa$.
\end{proposition}
\begin{proof}
Since $U_k=-U_k$, we have $\sigma(-\alpha)=\sigma(\alpha)$.
For each pair of opposite roots let $N_\alpha$ and $N_{-\alpha}$ be
$\lfloor(\sigma(\alpha)-1)/2\rfloor$ and $\lceil(\sigma(\alpha)-1)/2\rceil$,
in either order. Then $N_\alpha\ge0$ and $N(\alpha)=\sigma(\alpha)$ for all $\alpha\in\Delta$.

Let $\alpha,\beta,\alpha+\beta\in\Delta$ with $\sigma(\alpha)\ge\sigma(\beta)$.
Both $\alpha$ and $\beta$ lie in $U_{\sigma(\alpha)}$, so
$\sigma(\alpha+\beta)\le\sigma(\alpha)$. Hence
\[
 N_{\alpha+\beta}\le\Bigl\lceil\frac{\sigma(\alpha)-1}{2}\Bigr\rceil
 \le N_\alpha+1\le N_\alpha+N_\beta+1,
\]
which proves \eqref{eq:closed}. The last assertion follows from
Proposition~\ref{prop:subspaces} and Corollary~\ref{cor:exist}.
\end{proof}

\begin{example}\label{ex:osp}
Let $\g=\osp(1|2)$ and take the normalization $(h,h)=2$ for its
standard Cartan generator. Let $\alpha$ be the positive odd root.
The four integers of \cite{DGWY} correspond to the root vectors
$x_\alpha,y_\alpha,e_{2\alpha},f_{2\alpha}$, respectively. That is,
\[
 N_1=N_\alpha,\qquad N_2=N_{-\alpha},\qquad
 N_3=N_{2\alpha},\qquad N_4=N_{-2\alpha}.
\]
Here $h^\vee=3/2$. If $N_1+N_2\ne N_3+N_4$, every $\Mhat(\varphi)$
is reducible. Otherwise set $N=N_1+N_2+1$. Since $\dim\h=1$,
Theorem~\ref{thm:main} becomes
\[
 \Mhat(\varphi)\text{ is irreducible}\quad\Longleftrightarrow\quad
 \varphi(h(N))\ne0\ \text{ and }\ \kappa\ne-\tfrac32 .
\]
This recovers the criterion of \cite{DGWY} in the range $N\ge1$.
\end{example}

\begin{example}\label{ex:sl21}
Let $\g=\slie(2|1)$ with $(a,b)=\str(ab)$. Denote the roots of
$E_{12},E_{23},E_{13}$ by $\alpha,\beta,\gamma$, respectively.
Then $\alpha$ is even, $\beta$ and $\gamma=\alpha+\beta$ are odd.
We have
\[
 \begin{aligned}
 e_\alpha&=E_{12},& f_\alpha&=E_{21},& h_\alpha&=E_{11}-E_{22},\\
 x_\beta&=E_{23},& y_\beta&=E_{32},& h_\beta&=E_{22}+E_{33},\\
 x_\gamma&=E_{13},& y_\gamma&=E_{31},& h_\gamma&=h_\alpha+h_\beta.
 \end{aligned}
\]
Take
\[
 N_\alpha=N_{-\alpha}=N_\beta=N_\gamma=0,\qquad
 N_{-\beta}=N_{-\gamma}=1 .
\]
All root vectors in $S$ have index at least one and $S$ contains
every root vector of index at least two. Thus \eqref{eq:closed} holds.
We have
\[
 N(\alpha)=1,\qquad N(\beta)=N(\gamma)=2 .
\]
By \eqref{eq:tail}, $\varphi(h_\alpha(2))=0$ and hence
$\varphi(h_\gamma(2))=\varphi(h_\beta(2))$. Since $h^\vee=1$,
Theorem~\ref{thm:main} gives
\[
 \Mhat(\varphi)\text{ is irreducible}\quad\Longleftrightarrow\quad
 (\kappa+1)\varphi(h_\alpha(1))\varphi(h_\beta(2))\ne0 .
\]
For instance, take $\kappa=0$ and $\varphi(h_\alpha(1))=\varphi(h_\beta(2))=1$,
with all other values on the currents of $h_\alpha,h_\beta$ equal
to zero. This gives an irreducible module with two distinct values
of $N(\alpha)$.
\end{example}

\Needspace{16\baselineskip}
\begin{example}\label{ex:psl}
Let $\g=\psl(2|2)$ with the form induced by the supertrace. Let
$H_1,H_2$ be the images of $E_{11}-E_{22}, E_{33}-E_{44}$, and let
$\eps,\delta$ be the dual coordinates on $\h$. The even roots are
$\pm2\eps,\pm2\delta$. Each of the four odd roots $\pm\eps\pm\delta$
has multiplicity two. Thus the even and odd terms in \eqref{eq:trace}
cancel and $h^\vee=0$.

Since the form on $\h$ has matrix $\operatorname{diag}(2,-2)$,
Theorem~\ref{thm:main} gives the following criterion.
The module $\Mhat(\varphi)$ is irreducible if and only if $\kappa\ne0$ and
\[
 \begin{aligned}
 \varphi(H_1(j))&\ne0                  &&\text{for } j=N(2\eps),\\
 \varphi(H_2(j))&\ne0                  &&\text{for } j=N(2\delta),\\
 \varphi(H_1(j))&\ne \varphi(H_2(j))   &&\text{for } j=N(\eps+\delta),\\
 \varphi(H_1(j))&\ne-\varphi(H_2(j))   &&\text{for } j=N(\eps-\delta).
 \end{aligned}
\]
For a common value $N$, the criterion reduces to
\[
 \kappa\varphi(H_1(N))\varphi(H_2(N))\ne0,\qquad
 \varphi(H_1(N))\ne\pm\varphi(H_2(N)).
\]
\end{example}

\begin{remark}\label{rem:boundary}
The assumption $N(\alpha)\ge1$ in Theorem~\ref{thm:main} is essential
for the stated criterion. For $\g=\slie_2$ with the usual generators
$e,h,f$, take $N_\alpha=-1$ and $N_{-\alpha}=0$. Then $N(\alpha)=0$
and $\Mhat(\varphi)$ is the restriction of an affine Verma module.
Take $\varphi(h(0))=1$ and $\kappa=0$. Although both nonvanishing conditions
in the theorem hold, $f(0)^2u$ generates a proper submodule. Indeed,
\[
 e(0)f(0)^2u=2f(0)(h(0)-1)u=0,\qquad
 (\g\otimes t\C[t])f(0)^2u=0 .
\]
By PBW the submodule it generates is spanned by products of negative
currents and powers of $f(0)$ applied to $f(0)^2u$, so it does not
contain $u$.
\end{remark}

\Needspace{14\baselineskip}
\subsection{Isomorphisms at noncritical levels}\label{subsec:iso}

Let $(S,\varphi)$ and $(S',\varphi')$ be two sets of data as in
Theorem~\ref{thm:main}, both of noncritical level. For each odd root
$\beta$, set
\[
 s_\beta=N_\beta-N'_\beta,\qquad m_\beta=\dim\g_\beta .
\]
Choose one root from each pair $\{\beta,-\beta\}$ in $\Delta_{\bar1}$
and denote the resulting set by $\Delta_{\bar1}^+$. The multiplicity
$m_\beta$ is two for $\psl(2|2)$ and one otherwise.

\begin{theorem}\label{thm:iso-hat}
Suppose that $\Mhat(\varphi)$ is irreducible. Then
$\Mhat(\varphi)\cong\Mhat(\varphi')$ if and only if the following conditions hold.
\begin{enumerate}[label=\textup{(\roman*)},leftmargin=2.4em,itemsep=4pt,topsep=4pt]
\item $N_\alpha=N'_\alpha$ for $\alpha\in\Delta_{\bar0}$ and
$N(\beta)=N'(\beta)$ for $\beta\in\Delta_{\bar1}$.
\item $\varphi(K)=\varphi'(K)$ and $\varphi(h(j))=\varphi'(h(j))$
for all $h\in\h$ and $j\ge1$.
\item For every $h\in\h$,
\[
 \varphi'(h(0))-\varphi(h(0))
 =\sum_{\beta\in\Delta_{\bar1}^+}m_\beta s_\beta\beta(h),
 \qquad \sum_{\beta\in\Delta_{\bar1}^+}m_\beta s_\beta\in2\Z .
\]
\end{enumerate}
\end{theorem}
\Needspace{6\baselineskip}
\begin{proof}
Write $u,u'$ for the cyclic vectors. Suppose the modules are isomorphic.
For an even root $\alpha$ and $0\ne a\in\g_\alpha$, the operator $a(m)$
kills $u$ if $m>N_\alpha$. For $m\le N_\alpha$ it acts injectively,
since we may place this even generator first in a PBW basis.
Thus $N_\alpha=N'_\alpha$. The action of $K$ determines the level.
For $j>0$ the operator $h(j)-\varphi(h(j))$ is locally nilpotent by
the proof of Lemma~\ref{lem:sing}. Hence $\varphi(h(j))$ is the only eigenvalue
of $h(j)$, proving (ii). Both modules are irreducible, so by
Theorem~\ref{thm:main} and \eqref{eq:tail},
\[
 N(\beta)=\max\{j\ge1\mid\varphi(h_\beta(j))\ne0\}
         =N'(\beta)\qquad(\beta\in\Delta_{\bar1}).
\]
This proves (i).

Assume (i) and (ii). Choose $0\ne a_\xi\in\g[\xi]$ for each odd
weight $\xi\in\Phi$. List the currents
\[
 a_\xi(m),\qquad \xi\in\Phi,\quad |\xi|=\bar1,\quad N'_\xi<m\le N_\xi,
\]
in PBW order as $z_1,\ldots,z_s$. Set $X=z_1\cdots z_s$, with $X=1$
if $s=0$. By PBW, $Xu\ne0$.

Apply Lemma~\ref{lem:grading} to $S'$ and let $L'$ be its positive
degree part. Thus $S'=\C K\oplus\h(0)\oplus L'$. By (i), the $z_i$
form a basis of a complement of $L'\cap S$ in $L'$. On $\Mhat(\varphi)$
define an $L'$-action by $x\cdot v=xv-\varphi'(x)v$.
This is well defined since $\varphi'$ is an even homomorphism.
By (ii), $(L'\cap S)\cdot u=0$. Also $X\cdot u=Xu$ since each $z_i$ is odd.

Extend $z_1,\ldots,z_s$ to an ordered basis of $L'$ by appending
a basis of $L'\cap S$ homogeneous with respect to both parity and the
real grading associated with $S'$. For $x\in L'$ of degree $r>0$,
each PBW term of $xX$ in $U(L')$ has degree $r+\deg X>\deg X$.
A PBW monomial in the $z_i$ alone has degree at most $\deg X$,
since each $z_i$ has positive degree and occurs at most once, even
if $z_i^2\ne0$. Thus every term ends in a factor from $L'\cap S$, so
$(x-\varphi'(x))Xu=(xX)\cdot u=0$. By linearity this holds for all
$x\in L'$.

By (i), $s_{-\beta}=-s_\beta$. There are $m_\beta$ weights $\xi\in\Phi$
restricting to $\beta$. Thus if $s_\beta>0$, the pair $\{\beta,-\beta\}$
contributes $m_\beta s_\beta$ factors of weight $\beta$ to $X$.
If $s_\beta<0$, it contributes $-m_\beta s_\beta$ factors of weight
$-\beta$. Hence for all $h\in\h$,
\[
 h(0)Xu=\Bigl(\varphi(h(0))+\sum_{\beta\in\Delta_{\bar1}^+}
 m_\beta s_\beta\beta(h)\Bigr)Xu,\qquad
 |Xu|\equiv\sum_{\beta\in\Delta_{\bar1}^+}m_\beta|s_\beta|\pmod 2.
\]
Both expressions are independent of the choice of representatives.

Under an isomorphism $\Mhat(\varphi)\to\Mhat(\varphi')$, the image of
$Xu$ is singular by \eqref{eq:sing}, hence a nonzero multiple of $u'$
by Lemma~\ref{lem:unique}. This proves (iii), since the isomorphism preserves
weights and parity and $|s_\beta|\equiv s_\beta\pmod 2$.

Conversely, suppose (i)--(iii) hold. Then $Xu$ is even and
$h(0)Xu=\varphi'(h(0))Xu$ for all $h\in\h$. Thus $u'\mapsto Xu$ defines
a nonzero homomorphism
$\Mhat(\varphi')\to\Mhat(\varphi)$. Conditions (i) and (ii) imply
that $\varphi'$ also satisfies \eqref{eq:regular}. Hence both modules
are irreducible by Theorem~\ref{thm:main}, and the homomorphism is
an isomorphism.
\end{proof}

For $\osp(1|2)$, use the notation of Example~\ref{ex:osp}.
Since $N_3=2N_1-2r+1$ in \cite{DGWY}, condition (i) gives
$N_1-N'_1=r-r'$.
Thus (iii) reads $\varphi(h(0))+r=\varphi'(h(0))+r'$ and $r-r'\in2\Z$.

In Example~\ref{ex:sl21} both $s_\beta$ and $s_\gamma$ can be odd.
Take the irreducible module given there and interchange $0$ and $1$
on each pair of opposite odd roots, keeping the even bounds fixed.
Keep the values in (ii) and set
$\varphi'(h(0))=\varphi(h(0))-(\beta+\gamma)(h)$.
Then $u'\mapsto E_{32}(1)E_{31}(1)u$ gives an isomorphism.

\Needspace{12\baselineskip}
\begingroup
\linespread{1.05}\selectfont
\setlength{\abovedisplayskip}{4pt plus 1pt minus 1pt}
\setlength{\belowdisplayskip}{\abovedisplayskip}
\setlength{\abovedisplayshortskip}{2pt plus 2pt}
\setlength{\belowdisplayshortskip}{3pt plus 2pt minus 1pt}
\setlength{\parskip}{1.5pt plus .5pt minus .5pt}
\section{Modules over \texorpdfstring{$\gtilde$}{the extended affine Lie superalgebra}}\label{sec:extended}

Under the assumptions of Theorem~\ref{thm:main}, consider the
$\gtilde$-module $\Mtilde(\varphi)$ of Section~\ref{subsec:induced}.
As in the rank-one cases \cite[\S4]{FGXZ2025} and \cite[\S4]{DGWY},
we use the affine Casimir operator $\Omega=2(\kappa+h^\vee)d+T(0)$.
For $\lambda\in\C$, set
\[
 \Mtilde(\varphi,\lambda)=
 \Mtilde(\varphi)/(\Omega-\lambda)\Mtilde(\varphi).
\]

\begin{theorem}\label{thm:extended}
The $\gtilde$-module $\Mtilde(\varphi)$ is reducible, and
$\Mtilde(\varphi,\lambda)\ne0$ for every $\lambda\in\C$.
For any $\lambda\in\C$, the module $\Mtilde(\varphi,\lambda)$ is
irreducible if and only if
\[
 \kappa\ne-h^\vee\qquad\text{and}\qquad
 \varphi(h_\alpha(N(\alpha)))\ne0\quad\text{for all }\alpha\in\Delta.
\]
\end{theorem}
\begin{proof}
Fix $\lambda\in\C$. We distinguish two cases according to whether
the coefficient of $d$ in $\Omega$ vanishes.

\proofcase{1} Suppose that $\kappa\ne-h^\vee$.
Since $T(0)$ preserves $1\otimes\Mhat(\varphi)$ and commutes with $d$,
the leading term of $(\Omega-\lambda)^j(1\otimes v)$ in $d$ is
$(2(\kappa+h^\vee))^j d^j\otimes v$ for $0\ne v\in\Mhat(\varphi)$.
Hence, as $\ghat$-modules,
\begin{equation}\label{eq:Omega-sum}
 \Mtilde(\varphi)=\bigoplus_{j\ge0}
    (\Omega-\lambda)^j(1\otimes\Mhat(\varphi)).
\end{equation}
Thus $(\Omega-\lambda)\Mtilde(\varphi)$ is a nonzero proper submodule.
The map $v\mapsto\overline{1\otimes v}$ is a $\ghat$-module
isomorphism from $\Mhat(\varphi)$ onto $\Mtilde(\varphi,\lambda)$.
Under this identification,
\[
 d=\frac{\lambda-T(0)}{2(\kappa+h^\vee)} .
\]
Every $\ghat$-submodule is stable under $T(0)$ by smoothness, hence
also under $d$. The assertion follows from Theorem~\ref{thm:main}.

\Needspace{9\baselineskip}
\proofcase{2} Suppose that $\kappa=-h^\vee$.
Now $\Omega=T(0)$. By \eqref{eq:sug}, $T(0)$ commutes with
$\ghat$. Since it also commutes with $d$, we have
\[
 \Mtilde(\varphi,\lambda)\cong
 U(\gtilde)\otimes_{U(\ghat)} V,\qquad
 V=\Mhat(\varphi)/(T(0)-\lambda)\Mhat(\varphi).
\]
We show that $T(-2)V$ is a nonzero proper $\ghat$-submodule.

Use the length filtration and the algebra $A$ from the proof of
Proposition~\ref{prop:critical}. Let $P_0$ be the symbol of
$(T(0)-\lambda)u$ in length two. It contains no Cartan variables,
since two negative indices cannot have sum zero. Fix a positive
even root $\alpha$. For each $-N_{-\alpha}\le j\le N_\alpha$,
the monomial $e_\alpha(j)f_\alpha(-j)$ occurs in $P_0$ with
coefficient $2$, one from each order of the two root vectors.
There are $N(\alpha)\ge1$ such integers $j$. Thus the component
of $P_0$ of exterior degree zero is nonzero.

As in Proposition~\ref{prop:critical}, multiplication by $P_0$ is
injective. Since $T(0)$ commutes with $\ghat$, the leading symbol
of $(T(0)-\lambda)v$ is $P_0$ times that of $v$ for $v\ne0$.
Thus $T(0)-\lambda$ increases the largest PBW length by exactly two.
Let $\Mhat_{\le r}$ be the span of the PBW monomials of length at most
$r$ applied to $u$, with $\Mhat_{\le r}=0$ for $r<0$. Then
\[
 (T(0)-\lambda)\Mhat(\varphi)\cap \Mhat_{\le r}
     =(T(0)-\lambda)\Mhat_{\le r-2}.
\]
The associated graded space of $(T(0)-\lambda)\Mhat(\varphi)$ is
therefore $P_0A$, so $\operatorname{gr} V\cong A/(P_0)\ne0$.

Since $T(-2)$ commutes with all currents, it commutes with $T(0)$
by smoothness. Thus it acts on $V$ and induces multiplication by
the class of $P$ on $\operatorname{gr}V$, where $P$ is the symbol
of $T(-2)u$ in Proposition~\ref{prop:critical}. With respect to an
orthonormal basis $\{h_i\}_{i=1}^{\dim\h}$ of $\h$, $P$ is monic of degree
two in $h_1(-1)$. Since $P_0$ involves only root variables, $P$
remains monic in $h_1(-1)$ modulo $(P_0)$. Hence multiplication by
$P$ is injective on $A/(P_0)$. It follows that $T(-2)$ increases the
filtration degree of every nonzero vector of $V$ by two.
Thus $T(-2)V$ is nonzero and does not contain the image of $u$.
Inducing from $\ghat$ to $\gtilde$ and using PBW, we obtain
\[
 0\ne\C[d]\otimes T(-2)V
 \subsetneq\C[d]\otimes V\cong\Mtilde(\varphi,\lambda).
\]
This proves the reducibility of both $\Mtilde(\varphi,\lambda)$
and $\Mtilde(\varphi)$.
\end{proof}

We leave the classification of irreducible quotients at the critical
level to a separate paper.

\begin{corollary}\label{cor:extended}
Suppose that $\Mhat(\varphi)$ is irreducible. Every nonzero
$\gtilde$-submodule of $\Mtilde(\varphi)$ is of the form
$p(\Omega)\Mtilde(\varphi)$ for a unique monic polynomial
$p\in\C[t]$. The irreducible subquotients of $\Mtilde(\varphi)$
are precisely the pairwise nonisomorphic modules
$\Mtilde(\varphi,\lambda)$, $\lambda\in\C$.
\end{corollary}
\begin{proof}
By Theorem~\ref{thm:main}, $\kappa\ne-h^\vee$.
Take $\lambda=0$ in \eqref{eq:Omega-sum} and let $W$ be a nonzero
$\gtilde$-submodule. Choose the least $s\ge0$ such that
\[
 W\cap F_s\ne0,\qquad
 F_s=\bigoplus_{j=0}^s\Omega^j(1\otimes\Mhat(\varphi)).
\]
The map
\[
 W\cap F_s\longrightarrow\Mhat(\varphi),\qquad
 \sum_{j=0}^s\Omega^j(1\otimes v_j)\longmapsto v_s
\]
is an injective $\ghat$-module homomorphism by minimality of $s$,
and is surjective by irreducibility. The preimage of $u$ is an $\h(0)$-weight vector satisfying
\eqref{eq:sing}. Since $\Omega$ commutes with $\ghat$, the same is
true of each nonzero coefficient $v_j$. By Lemma~\ref{lem:unique}
this preimage is $p(\Omega)(1\otimes u)$
for a monic polynomial $p$ of degree $s$. Since $1\otimes u$
generates $\Mtilde(\varphi)$, we have $p(\Omega)\Mtilde(\varphi)\subseteq W$.
Division by $p(\Omega)$ in \eqref{eq:Omega-sum} leaves a remainder
in $W$ of degree less than $s$, which is zero by minimality.
Thus $W=p(\Omega)\Mtilde(\varphi)$. Any monic generator has degree $s$
and gives the same preimage of $u$, proving uniqueness.

By \eqref{eq:Omega-sum}, multiplication by $p(\Omega)$ is injective.
Thus every nonzero submodule is isomorphic to $\Mtilde(\varphi)$.
Since every nonconstant polynomial over $\C$ has a linear factor,
the maximal submodules are precisely $(\Omega-\lambda)\Mtilde(\varphi)$
by Theorem~\ref{thm:extended}. Distinct values of $\lambda$ give
distinct actions of $\Omega$ on the quotients.
\end{proof}

\Needspace{12\baselineskip}
We now return to the two sets of data in Section~\ref{subsec:iso}.
At noncritical levels, isomorphisms for $\gtilde$ reduce to those
for $\ghat$.

\begin{theorem}\label{thm:iso-tilde}
Suppose that both levels are noncritical. Then
\begin{enumerate}[label=\textup{(\arabic*)},leftmargin=2.2em,itemsep=4pt,topsep=4pt]
\item $\Mtilde(\varphi)\cong\Mtilde(\varphi')$ if and only if
$\Mhat(\varphi)\cong\Mhat(\varphi')$.
\item $\Mtilde(\varphi,\lambda)\cong\Mtilde(\varphi',\lambda')$
if and only if $\Mhat(\varphi)\cong\Mhat(\varphi')$ and $\lambda=\lambda'$.
\end{enumerate}
In particular, if $\Mhat(\varphi)$ is irreducible, the condition on the
$\ghat$-modules in both assertions is equivalent to
\textup{(i)--(iii)} of Theorem~\ref{thm:iso-hat}.
\end{theorem}
\begin{proof}
Every $\gtilde$-isomorphism preserves the level and intertwines
$\Omega$ by smoothness. Thus an isomorphism in (1) induces an
isomorphism modulo $\Omega$, while one in (2) forces $\lambda=\lambda'$.
In either case restriction of the resulting quotient modules to $\ghat$
gives $\Mhat(\varphi)\cong\Mhat(\varphi')$ by Case~1 in the proof of
Theorem~\ref{thm:extended}.

Conversely, a $\ghat$-isomorphism extends by induction to a
$\gtilde$-isomorphism. Since the latter intertwines $\Omega$, it descends
to the quotients by $\Omega-\lambda$ for every $\lambda\in\C$.
\end{proof}

\clearpage
\endgroup
\appendix
\section{Classification of basic classical Lie superalgebras}\label{app:roots}

For $\g_{\bar1}\ne0$, Kac's classification gives the following list
\cite[Theorem~2 and Proposition~2.5.5]{Kac1977}. We use
$\slie_1=\mathfrak{so}_1=0$.

\begin{center}
\renewcommand{\arraystretch}{1.3}
\begin{tabular*}{\linewidth}{@{\extracolsep{\fill}}lll@{}}
\hline
\textbf{Type and realization} & \textbf{Parameters} & \textbf{Even part} $\g_{\bar0}$\\
\hline
$A(m,n)=\slie(m{+}1|n{+}1)$ & $m>n\ge0$
 & $\slie_{m+1}\oplus\slie_{n+1}\oplus\C$\\
$A(n,n)=\psl(n{+}1|n{+}1)$ & $n\ge1$
 & $\slie_{n+1}\oplus\slie_{n+1}$\\
$B(m,n)=\osp(2m{+}1|2n)$ & $m\ge0,\ n\ge1$
 & $\mathfrak{so}_{2m+1}\oplus\mathfrak{sp}_{2n}$\\
$C(n)=\osp(2|2n{-}2)$ & $n\ge3$
 & $\C\oplus\mathfrak{sp}_{2n-2}$\\
$D(m,n)=\osp(2m|2n)$ & $m\ge2,\ n\ge1$
 & $\mathfrak{so}_{2m}\oplus\mathfrak{sp}_{2n}$\\
$D(2,1;\alpha)$ & $\alpha\in\C\setminus\{0,-1\}$ & $\slie_2^{\oplus 3}$\\
$F(4)$ & & $\mathfrak{so}_7\oplus\slie_2$\\
$G(3)$ & & $\mathfrak g_2\oplus\slie_2$\\
\hline
\end{tabular*}
\end{center}

In type $A$ we may interchange the two diagonal blocks.
The isomorphism $\osp(2|2)\cong\slie(2|1)$ accounts for the
lower bound in type $C$ \cite[\S3]{KMP}.

Two parameters for $D(2,1;\alpha)$ give isomorphic superalgebras if
and only if they lie in the same orbit under $\alpha\mapsto\alpha^{-1}$ and
$\alpha\mapsto-1-\alpha$. The orbit $\{1,-2,-\tfrac12\}$ gives $\osp(4|2)$
\cite[Proposition~2.5.4 and the subsequent remark]{Kac1977}.

\Needspace{8\baselineskip}
\section*{Acknowledgments}
Part of this work was carried out during the first author's visit to Wilfrid Laurier University,
and the authors gratefully acknowledge the hospitality of Professor Kaiming Zhao and Wilfrid Laurier University.
L.D. is partially supported by NSF of China (Grant 12501033) and the Guangdong Basic and Applied Basic Research Foundation (Grant 2024A1515110043). X.G. is partially supported by NSF of China (Grant 12471024).
Y.W. is partially supported by NSF of China (Grant No.~12271383).

\Needspace{10\baselineskip}

\end{document}